\documentclass[11pt]{amsart}
\usepackage{fullpage}
\usepackage[centertags]{amsmath}
\usepackage{mathtools}
\usepackage{amsfonts}
\usepackage{amssymb}
\usepackage{amsthm}
\usepackage{pstricks}
\usepackage{epsfig}
\usepackage{pst-grad} 
\usepackage{pst-plot} 
\usepackage{wrapfig}
\usepackage{amsfonts}
\usepackage{graphicx}
\usepackage[margin=0.6in]{geometry}
\usepackage{tikz-layers}
\usepackage[normalem]{ulem}
\usepackage[utf8]{inputenc}
\usepackage{amsmath}
\usepackage{amssymb}
\usepackage{bm}
\usepackage{comment}
\usepackage{tikz}
\usepackage{caption}
\usepackage{subcaption}
\usetikzlibrary{positioning}
\usetikzlibrary{decorations.markings}
\usepackage{pgfplots}
\usepackage{pst-node}
\usepackage{tikz-cd} 
\usepackage{hyperref}
\usepackage{soul}
\usepackage[capitalise,noabbrev]{cleveref}
\Crefname{propo}{Proposition}{Propositions}
\Crefname{coro}{Corollary}{Corollaries}
\Crefname{rem}{Remark}{Remarks}
\pgfplotsset{compat=newest}
\usepgfplotslibrary{fillbetween}

\newcommand\phantomarrow[2]{%
  \setbox0=\hbox{$\displaystyle #1\to$}%
  \hbox to \wd0{%
    $#2\mapstochar
     \cleaders\hbox{$\mkern-1mu\relbar\mkern-3mu$}\hfill
     \mkern-7mu\rightarrow$}%
  \,}

\newcommand{\zh}{\textcolor{red}}

\newtheorem{theo}{Theorem}[section]
\newtheorem{coro}[theo]{Corollary}
\newtheorem{lemma}[theo]{Lemma}

\newtheorem{eg}[theo]{Example}

\newtheorem{rem}[theo]{Remark}

\newtheorem{propo}[theo]{Proposition}
\newtheorem{defi}[theo]{Definition}

\newcommand{\R}{{\mathbb R}}
\newcommand{\C}{{\mathbb C}}

\newcommand{\Z}{{\mathbb Z}}
\newcommand{\B}{{\mathbb B}}
\newcommand{\N}{{\mathbb N}}
\newcommand{\F}{{\mathbb F}}
\newcommand{\D}{{\mathbb D}}
\newcommand{\T}{{\mathbb T}}

\newcommand{\CP}{\C{\mathbb P}}

\newcommand{\al}{\alpha}

\DeclareMathOperator\supp{supp}
\newtheorem*{THMA}{Theorem A}

\newtheorem*{THMB}{Theorem B}

\newtheorem*{THMC}{Theorem C}

\usepackage{hyperref} 

\newcommand\restr[2]{{
  \left.\kern-\nulldelimiterspace 
  #1 
  \vphantom{\big|} 
  \right|_{#2} 
  }}
\title{Topological dynamics for certain non-elementary groups of Automorphisms of $\C^2$}
\author{Andres Quintero Santander}
\address{Andres Quintero Santander: Department of Mathematics\\ IU Indianapolis\\ 402 North Blackford Street room LD270\\Indianapolis, IN 46202-3267, USA}
\email{aequinte@iu.edu}

\date{\today}
\begin{document}

\begin{abstract} Using the methodology developed in \cite{RebeloLoray} we show that the parameter space of small perturbations of a given H\'enon map $h_1$ contains an open set $U(h_1)$ such that for any H\'enon type perturbation $h_2$ of $h_1$ with parameters chosen from $U(h_1)$, the group generated by these two maps is non-elementary and acts minimally on some large open subset of $\C^2$ containing the union of the forward and backward filled Julia sets of $h_1$ and $h_2$ (except for at most one common fixed point of $h_1$ and $h_2$.) Moreover, if we conjugate $h_2$ by a small rotation of the real plane then the group generated by the two maps has a non-empty Fatou set and any stationary probability measure in $\C^2$ (for a measure supported in the generators of the group)  is supported on a compact set.  We discuss some examples and other dynamical properties of these groups.
\end{abstract}

\thanks{}



\maketitle

\section{Introduction}
We consider the holomorphic dynamics induced by \textbf{``non-elementary"} group actions on complex manifolds (see \cref{Defi: Non elementary}.) The reader may refer to \cite{Simmons} for the motivations and the basics of several different approaches to the topic in the case of group actions on a compact manifold.  Our approach is slightly different as we consider our phase space to be a non-compact manifold. This context offers somewhat different challenges than those of the compact setting. Some previous work in the non-compact case has been studied in the context of the ``Markoff-type" surfaces, these examples are interesting because they connect to several other areas of Mathematics. See, e.g. \cite{CantatMarkov, cantat2009,Rebelo/Roeder} and \cite{cantatstationary}.

In this work we are going to consider a somewhat simpler situation: the dynamics of a non-elementary 
 group acting on $\C^2$ by H\'enon type maps. Some work has been done in the sense of semigroup actions, e.g. \cite{Bera-semigroups} showed the existence of Green functions  generated by finitely many H\'enon maps with the same attracting and repelling directions at infinity and in \cite{Bera-Verma, Bera-Verma2} the authors worked on the topic of groups and semigroups of automorphisms induced (both locally and globally) by H\'enon maps. In the work of \cite{sumi2026randomdynamicalsystemspolynomial} the topic of the dynamics of semigroups generated by H\'enon maps is touched but now from the perspective of random dynamics by setting a Markov process framework. Another possible perspective from a random dynamics point of view is that of stationary measures, in this sense, we refer the reader to the recent works of Nerri\`ere \cite{nerriere2026randomdynamicsplanepolynomial, nerriere2randomproductsbirationalmaps} and also of \cite{dujardin2026polynomialautomorphismsc2equilibrium} in which certain rigidity results are established for the stationary measures for a probability measure supported by finitely many H\'enon type maps. These works use (between other tools) the Bass-Serre theory approach to polynomial automorphisms developed by \cite{lamy2000automorphismes,LamyTitsalternative}. Our works are similar in spirit, nevertheless some of our methods are quite different. Indeed, the core of this work came from the work of Loray and Rebelo \cite{RebeloLoray} arising in the context of holomorphic foliations. 

\subsection{H\'enon maps and non-elementary groups}

A classical map in the theory of several variables complex dynamics is the H\'enon map: 

\begin{defi}
    Let $P\in \C[y]$ with $\deg P\geq 2$ and $\delta\in\C\setminus\{0\}.$  A  generalized Hénon map is a self-map of $\C^2$ with the form: 

   \begin{equation*}
       h(x,y)=\left(y,P(y)-\delta x\right).
   \end{equation*}
\end{defi}
The H\'enon maps are part of a greater family of self-maps of $\C^2$ called the polynomial automorphisms of $\C^2$. We will denote this family by $\mbox{Aut}[\C^2]:=\left\{f:\C^2\to\C^2: f \,\,\,\mbox{is a polynomial injective map}\right\}$. It is not difficult to see that this space happens to be a group under composition.
More generally, we say that a self-map $H$ of $\C^2$ is of \textbf{H\'enon type} (see for example \cite{bedford-henon} and \cite{lamy2000automorphismes}) if it can be written as 
\begin{equation*}
    H=\varphi^{-1}\circ\left( h_n\circ\dots\circ h_1\right)\circ\varphi
\end{equation*}
 where each $h_i(x,y)=\left(y,P_i(y)-\delta x\right)$ is a generalized H\'enon map and $\varphi\in \mbox{Aut}[\C^2]$.
 It is classical to consider the following sets for a H\'enon type map $H$:
 \begin{defi} The forward and backward filled Julia sets of the map $H$ are defined as follows
     $$K^{\pm}(H):=K^{\pm}_H=\{P\in\C^2: (H^{\pm n}(P))_{n=0}^\infty\,\,\mbox{is bounded}\}.$$
 \end{defi}
Let $h_1(x,y)=(y,P(y)-\delta x)$ be a generalized H\'enon map, on this paper we will study some dynamical properties of a group action on $\C^2$ induced by a group $\Gamma$ generated by $h_1$ and a generic H\'enon type perturbation $h_2$ of $h_1$ such that the group $\Gamma=\langle h_1, h_2\rangle$ is a non-elementary group, we define this concept next:
\begin{defi}\label{Defi: Non elementary}
A group $\Gamma$ of holomorphic maps on a complex surface $S$ is called non-elementary if it contains two elements $f$ and $g$ each of which has positive topological entropy and such that the subgroup $\langle f,g\rangle\leq \Gamma$ is a non-abelian free group.    
\end{defi}

\subsection{Statement of Results}\label{SEC: Main results}
In this paper we parametrize the space of generalized H\'enon maps $h(x,y)=\left(y,P(y)-\delta x\right)$ of degree $d$ by $(\C\setminus\{0\})^2\times \C^d\ni(\delta, a_d, a_{d-1},\dots ,a_0)$ where $P(y)=a_dy^d+\dots +a_1y+a_0$.
Our main result is the following: 
\begin{THMA}
    Let $h_1$ be a generalized H\'enon map. There is a non-empty open set $U(h_1)\subset (\C\setminus\{0\})^2\times \C^d$ with the parameters of $h_1$ in 
    $\partial U(h_1)$ such that for any generalized H\'enon map $h_2$ with parameters in $U(h_1)$ the group $\langle h_1, h_2\rangle$ is non-elementary and there is an open set $V$ containing $K^+(h_1)\cup K^-(h_1)\cup K^+(h_2)\cup K^-(h_2)$ with minimal dynamics on it (except by perhaps one common fixed point of $h_1$ and $h_2$).
\end{THMA}
One may ask if such groups act minimally on all of $\C^2$. It is expected that this minimality is not global (see for example \cite[Theorem 3.9]{lamy2000automorphismes}). To give a simple example of a non-elementary group generated by H\'enon type maps such that the dynamics is not minimal everywhere but it is minimal on a large open set, we present the following result: the first item was listed first in the research announcement \cite{Quintero-Santander2026} and showcases the existence of an unbounded Fatou component for some examples of non-elementary groups generated by H\'enon type maps. The second item is a simple adaptation of the proof of \textbf{Theorem A}.
\begin{THMB}\label{Theorem A}
Let $h_1$ and $h_2$ be two generalized H\'enon maps and $\Gamma'=\langle h_1,\tilde{h}_2\rangle$ where  $\tilde{h}_2:=R_{\theta}^{-1}\circ h_2\circ R_{\theta}$ and with $\theta\in(0,2\pi)\setminus\{\frac{\pi}{2},\frac{3\pi}{2},\pi\}.$ Then:
\begin{itemize}
    \item[(i)] The Fatou set $\mathcal{F}(\Gamma')$ is non-empty.
    \item[(ii)] Let $U(h_1)$ be the open set prescribed in \textbf{Theorem A}. If the parameters of $h_2$ are chosen from $U(h_1)$ and if $0<\theta<<1$ is small enough then $\Gamma'$ acts minimally on some large open set (minus possibly one point) containing $K^+(h_1)\cup K^-(h_1)\cup K^+(\tilde{h}_2)\cup K^-(\tilde{h}_2)$.
\end{itemize}
\end{THMB}
Existence of Fatou components for the dynamics on Markoff-type surfaces has been shown using methods from Teichm\"uller Theory (see \cite[Sec. 4.1]{cantat2009}) and later generalized using the Bowditch set in \cite[Theorem E]{Rebelo/Roeder}).   The construction in \textbf{Theorem B} is far simpler because the H\'enon-type mappings offer far more flexibility. 
The next result is about the Random Dynamics for the group $\Gamma'$ in \textbf{Theorem B}: 
\begin{THMC}\label{THEOREM C}
Let $\nu$ be a probability measure  with $\supp \nu =\{h_1^{\pm 1},\tilde{h}_2^{\pm 1}\}$ defined as in \textbf{Theorem B}. If $\mu$ is a $\nu$-stationary Borel probability measure on $\C^2$ then $\supp\mu$ is compact.    
\end{THMC}
This theorem easily extends for $\nu$ finitely suported in $\{f^{\pm1}, g^{\pm 1}\}$ where $f$ and $g$ are two H\'enon type maps such that $\#\{I_f, I_g, I_{f^{-1}}, I_{g^{-1}}\}=4$ (where $I_h$ is the indeterminacy of $h$ as a self-map of $\CP^2$) and the proof is not much different from our original proof (see \cite{Quintero-Santander2026} or \cref{SEC: Proofs of old results}.) An independent work by \cite{nerriere2026randomdynamicsplanepolynomial} strongly generalized \textbf{Theorem C}, they proved that the same conclusion follows for $\nu$ supported in the generators of a non-elementary and purely loxodromic group $\Gamma_\nu$ generated by polynomial automorphisms of $\C^2$, (see Theorem 1.1 in \cite{nerriere2026randomdynamicsplanepolynomial}). 
\begin{rem}
We expect that many of the methods and results here generalize  for polynomial automorphisms of $\C^n$ but we focus on the case of groups generated by H\'enon type maps for simplicity.     
\end{rem} 
\subsection{Related results}
We first highlight that \textbf{Theorem A} is a generalization  (specifically for H\'enon type maps) of the classical result of \cite{lamy2000automorphismes}: 

\begin{theo}\label{Original Lamy theorem about density}\cite[Theorem 3.1]{lamy2000automorphismes}
Let $f,g \in \mbox{Diff}(\C^2,0)$ be two local diffeomorphisms fixing the origin of $\C^2$. If $D_0f$ and $D_0g$ generate a dense subgroup of $GL(2,\C)$ then the pseudo-group generated by $f$ and $g$ acts locally with dense orbits (i.e. minimally).     
\end{theo}
Notice that generically a H\'enon map $h$ fixing the origin and a small perturbation $g$ of $h$ also fixing the origin fulfill the hypothesis of this theorem because of \cite[Proposition 3.4]{lamy2000automorphismes}. One of the main goals of this paper is to show that for a fixed generalized H\'enon map $h_1$ fixing a point $P$ there are ``plenty" of H\'enon type perturbations $h_2$ of $h_1$ (that do not necessarily keep $P$ fixed) such that the group $\langle h_1, h_2\rangle$  still acts minimally locally on some ball around $P$, a secondary goal is to study how big actually is the maximal domain where minimality is achieved. This goal was accessible by using the machinery developed in \cite{RebeloLoray}  to give a finite list of sufficient conditions the H\'enon type map $h_2$ has to fulfill to accomplish the desired local density of the group.
\begin{rem}
    Notice that because of \cite[Theorem 3.9]{lamy2000automorphismes} there are not globally dense orbits for a group $G$ where all its elements (except the identity) are H\'enon type maps. A theorem of Lamy at \cite{LamyTitsalternative} says that for two generic H\'enon maps $h_1$ and $h_2$ that do not satisfy a relation $h_1^n=h_2^m$ for some $n,m\in\Z\setminus\{0\}$ then for some $k$ the group $G=\langle h_1^k,h_2^k\rangle$  is a free group and every of its elements (except the identity) is of H\'enon type. Then that means that generically the dynamics described in \textbf{Theorem A} will be strictly local. 
\end{rem}
Also, notice that the set of H\'enon type map generators of a group  $\Gamma$ has to be greater or equal than $2$ if it has locally dense behavior because of this well-known result from folklore:
\begin{theo}\label{Theo: folklore}  
   Let $h$ be a H\'enon map. For every point $P\in \C^2$ the closure of the orbit $\{h^n(P):n\in\Z\}$ has empty interior. 
\end{theo}
\subsection{Structure of the paper} In Section \ref{sec:preliminaries}, we fix the notation and recall the basic notions on the study of polynomial automorphisms of $\C^2$. We also define the concepts of local non-discreteness and of pseudo-group/pseudo-algebra and list some useful results. In Section \ref{sec: Minimality on some ball}, we prove that for any generalized H\'enon map $h_1$ there is an open set with the parameters of $h_1$ on its boundary such that for any generalized H\'enon map with parameters in this open set the group has locally non-discrete behavior, moreover, every point on a small ball (except maybe by one point) has dense orbit on this ball. We discuss implications and examples. In Section \ref{sec; estension of minimality}, we discuss the maximal domain where minimality is achieved and we prove \textbf{Theorem A}. In Section \ref{SEC: Proofs of old results} we give the proofs of \textbf{Theorem B} and \textbf{Theorem C}. In \cref{sec: appendix A} we give the proof of \cref{Theo: folklore} and other statements.

\section*{Acknowledgments}
\small\noindent
The author was partially supported by NSF grant DMS-2154414 while completing this work. I thank my advisor Dr. Roland Roeder for his constant guidance and for the interesting questions. Thanks also to Krishna Kalidindi for the mathematical discussions. Also, I'm very grateful with Dr. Julio Rebelo for the useful suggestions. Finally, I also thank Arnaud Nerri\`ere who worked independently on the problem of stationary measures for his invaluable help and for the many interesting discussions that helped give shape to this work.
\section*{AI Disclosure}
During the preparation of this article, the author did not make use of AI for producing any of the results listed here.

\section{preliminaries}\label{sec:preliminaries}
\subsection{Bass-Serre tree for polynomial automorphisms of $\C^2$}
 The group $\mbox{Aut}[\C^2]$ can be expressed as an amalgamated product of two of its subgroups over their intersection. In this section, we introduce the Bass–Serre tree (cf. \cite{Serre1977Arbres}) associated with this decomposition and review some key consequences for groups generated by Hénon-type maps. To this end, consider the following subgroups of $\mbox{Aut}[\C^2]$:

\begin{align*}
E &= \left\{ (x,y) \mapsto (\alpha x+Q(y), \beta y+\gamma) \;\middle|\; \alpha,\beta,\gamma\in \C, \, \alpha\beta\neq 0, \, Q\in \C[y] \right\} \\[1ex]
A &= \left\{ (x,y) \mapsto (a_1x+b_1y+c_1, a_2x+b_2y+c_2) \;\middle|\; a_i, b_i,c_i\in\C, \, a_1b_2\neq a_2b_1 \right\}
\end{align*}
The following result of Jung (see for example \cite[Theorem 1.1]{lamy2000automorphismes}) illustrates the importance of these two subgroups and give us the framework to define the Bass-Serre tree for polynomial automorphisms of $\C^2$:
\begin{theo}[Jung]
 Every $\varphi\in\mbox{Aut}[\C^2]$ can be written as a composition $\varphi=a_1\circ e_1\circ\dots\circ a_n\circ e_n$ where $a_i\in A, e_i \in E$. This form is unique modulo the expressions 
 \begin{align*}
     a_j\circ e_j=(a_j\circ s)\circ(s^{-1}\circ e_j)\\
     e_{j-1}\circ a_j=(e_{j-1}\circ s')\circ(s'^{-1}\circ a_j).
 \end{align*}
 Where $s,s'\in S=A\cap E.$
\end{theo}
\begin{rem}
    In terms of the amalgamated product Jung's Theorem can be summarized as $\mbox{Aut}[\C^2]=A *_S E$.
\end{rem}
\begin{eg}
    For a generalized H\'enon map $ h(x,y)=\left(y,P(y)-\delta x\right)$ this decomposition is clear as $h(x,y)=a\circ e$ with $a(x,y)=(y,x)\in A$ and $e(x,y)=(P(y)-\delta x, y)\in E$.
\end{eg}
Now, let's define a graph as follows:
 \begin{align*}
\textbf{Vertices:} & \quad \text{Aut}[\C^2]/A \sqcup \text{Aut}[\C^2]/E \\
\textbf{Edges:}    & \quad \text{Aut}[\C^2]/S.
\end{align*}
Where vertices $\varphi_1A$ and $\varphi_2E$ are joined by an edge $\varphi_3S$ if and only if $\varphi_3S\subset\varphi_1A$ and $\varphi_3S\subset\varphi_2E.$
\begin{propo}
    This graph defines a tree called the Bass-Serre tree for $\mbox{Aut}[\C^2]$. 
\end{propo}
\begin{proof}
    To see that this graph is connected notice that for any $\psi\in\mbox{Aut}[\C^2]$, if $\psi$ has decomposition $\psi=a_1\circ e_1\circ\dots\circ a_n\circ e_n$ we can join vertices $\mbox{Id}A$ and $\psi A$ by the following path: 
    \[\begin{tikzcd}
	{\mbox{Id}A} & {a_1E} & {a_1\circ e_1 A} && \dots & {\psi E} & {} && {\psi A.}
	\arrow["{a_1S}", no head, from=1-1, to=1-2]
	\arrow["{a_1\circ e_1S}", no head, from=1-2, to=1-3]
	\arrow["{a_1\circ e_1\circ a_2S}", no head, from=1-3, to=1-5]
	\arrow[no head, from=1-6, to=1-5]
	\arrow["{a_1\circ e_1\circ a_2\circ e_2\circ\dots\circ a_n\circ e_n S}", no head, from=1-6, to=1-9]
\end{tikzcd}\]
Finally, notice that the graph does not have any loops, else, there will be a non-trivial relation $a_1\circ e_1\circ a_2\circ e_2\circ\dots\circ a_n\circ e_n =\mbox{Id}$, which goes against Jung's Theorem.
\end{proof}
If we identify each edge of this tree with the unit interval via an isometry, then every $g \in \operatorname{Aut}[\C^2]$ naturally defines a simplicial isometry of the Bass–Serre tree of $\operatorname{Aut}[\C^2]$ without edge inversion, by sending a vertex of the form $\varphi E$ to $(g \circ \varphi)E$ (and analogously for vertices of the form $\varphi A$). It is a classical result (see, for example, \cite{lamy2000automorphismes} or more recently \cite{nerriere2026randomdynamicsplanepolynomial}) that the action of a Hénon-type map \(H\) induces a hyperbolic isometry on this tree. Furthermore, this action corresponds to a translation along a unique geodesic \(\operatorname{Geo}(H)\) of positive, even translation length \(\ell(H) \). The following well-known result gives conditions that imply that the group generated by two H\'enon type maps has a copy of the free group in 2 generators:
\begin{propo}\cite[Corollary 2.14]{lamy2000automorphismes}\label{Lemma Lamy geodesics}
    Let $h_1$ and $h_2$ be of H\'enon type with $\operatorname{Geo}(h_1)\neq \operatorname{Geo}(h_2)$. If we let $N$ be the diameter of $\operatorname{Geo}(h_1)\cap\operatorname{Geo}(h_2)$. Then for every $n\in \N$ with \(\ell(h_1^n)>N \) and \(\ell(h_2^n)>N \) we have $\langle h_1^n, h_2^n\rangle\cong \Z*\Z.$
\end{propo}

\subsection{Local Non-Discreteness of groups generated by holomorphic maps}
In this section we define the Locally Non-discrete/Locally Discrete Dichotomy for groups of globally holomorphic mappings acting on a  complex manifold $M$.
\begin{defi}\cite{RebeloReis}\label{DEF: Local non discrete}
    Let $M$ be an connected complex manifold and let $\Gamma$ be a group of holomorphic diffeomorphisms of $M$. We call the group $\Gamma$ locally non-discrete on an open subset $U$ of $M$ if there exists a sequence of maps $(h_n)_{n=1}^\infty\subset \Gamma$  satisfying the following:
    \begin{enumerate}
        \item $\forall n\in\N$ $h_n\neq \mbox{Id}.$
        \item The sequence $(h_n)_{n=1}^\infty$ converges uniformly to the identity on compact subsets of $U.$
    \end{enumerate}
\end{defi}
If there is no such sequence for $U$ we say that the group $\Gamma$ is locally discrete on U. 
\begin{rem}
In our context the non-linearity of the mappings
allow for local non-discreteness to occur on a proper open subset $U \subset M$ in such a way that it does
not extend further.    
\end{rem}
In most situations, the manifold $M$ will be taken to be $\C^n$ (often simply $\C^2$) or the unit ball $\B^n \subset \C^n$. 
\subsection{Pseudo-groups on the unit ball and their Lie pseudo-algebras}\label{SEC: pseudo-groups}
In this section we recall the definition of pseudo-group, we also define its closure and their associated Lie pseudo-algebra. Let $\mathbb{B}^n_r$ be the ball of radius $r>0$ that is centered around the origin in $\C^n$. For mappings of the form $g:\mathbb{B}^n_r\to \C^n$ we consider the uniform norm $\left\|g\right\|_r:=\displaystyle\sup_{z\in\mathbb{B}^n_r}\left |f(z) \right| $.
\begin{defi}
    A pseudo-group $G$ on the unit ball $\mathbb{B}
    ^n$ is a set of biholomorphic mappings $g:U\to V$ where $U,V\subset\mathbb{B}
    ^n$ such that $G$ is closed under the following:
    \begin{itemize}
        \item[(i)] Restrictions: If $\left(g:U\to V\right)\in G$ and $W\subset U$ then $g|_{W}:W\to g(W)\in G$.
        \item[(ii)] Inversion: If $\left(g:U\to V\right)\in G$ then $\left(g^{-1}:V\to U\right)\in G$.
        \item[(iii)] Composition: If $\left(g:U\to V\right)\in G$ and If $\left(h:V\to W\right)\in G$ then $h\circ g\in G$.  
    \end{itemize}
\end{defi}
Given a collection of injective holomorphic maps $\{g_i:U_i\hookrightarrow \C^n\}_{i\in I}$ is natural to consider the pseudo-group $G=\langle g_i\rangle_i$ generated on $\mathbb{B}^n$ by this collection. This is defined as the smallest pseudo-group that contains the restriction of $g_i$ to the set $g_i^{-1}\left(g_i\left(U_i\cap\mathbb{B}^n\right)\cap\mathbb{B}^n\right).$ Later in Section \ref{SEC: 3.2 Existence of vector fields} we will consider pseudo-groups generated by  H\'enon type maps.
\begin{rem}
    The notion of local non-discreteness can be generalized to pseudo-groups by adding to \cref{DEF: Local non discrete} the following requirement: “The open set $U$ is contained in the domain of definition of the map $h_n$ (viewed as an element of the pseudo-group), for all $n$.”
\end{rem}
The following is a classical result of Ghys (see for example \cite[3.1]{RebeloLoray}) in the context of pseudo-groups that can be used (with some extra requirements) to derive a sequence exhibiting local non-discrete behavior:
\begin{lemma}[Ghys]\label{coro: Ghys} Let $f,g:\B^n\hookrightarrow\C^n$ be holomorphic maps considered as elements of a pseudo-group $G$ on the unit ball. Consider the sequence $\{S_k\}_{k=0}^\infty$ of subsets of $G$ defined by
\begin{itemize}
    \item[(i)] Let $S_0:=\{f,g,f^{-1},g^{-1}\}$. 
    \item[(ii)] Inductively let $S_{k+1}:=\{[F_k,F_k']: F_k,F_k'\in S_k\}$ for $k\in\N$.
\end{itemize}
If $f$ and $g$ are $\frac{1}{32}$-close to the identity (uniformly on the unit ball), then every element of $S_k$ is defined at least on the ball $\B^n_{1/2}$ and is $\frac{1}{2^{k+5}}$-close to the identity on this ball, for every $k\geq 1$.     
\end{lemma}
\begin{defi}
    We say that an injection $g:U\to V$ with $U,V\subset \mathbb{B}^n$ is approximated by the pseudo-group $G$ on $\mathbb{B}^n$ if there is a  sequence $\left(g_n:U_n\to V_n\right)_{n\in\N}\subset G$ such that:
    \begin{itemize}
        \item For all $K\subset U$ compact, there exists $N_K\in \N$ such that $K\subset U_n$ for $n\geq N_K.$
        \item $\left(g_n|_{K}\right)_{n\geq N_k}$ converges uniformly to $g|_{K}$.
    \end{itemize}
\end{defi}
This way we can define the closure $\overline{G}$ as the pseudo-group of all transformations approximated by $G$.
\begin{rem}
    It is possible to endow the space $\mbox{Diff}(\mathbb{B}^n)$ of all holomorphic transformations within $\mathbb{B}^n$with a topology such that the closure $\overline{G}$ coincides with the topological closure of the pseudo-group $G$. But this goes beyond what we will use on this paper.
\end{rem}

\begin{rem}
   Observe that \cref{coro: Ghys} does not guarantee the presence of a sequence exhibiting locally non-discrete behavior, because it may happen that the sets $\{S_k\}_{k=0}^\infty$ eventually degenerate to the singleton $\{Id\}$. Therefore, we must impose additional conditions to rule out this possibility. In our case this will be achieved by \cref{Lemma Lamy geodesics}.
\end{rem}

Now, we want to recall the definition of the (real) Lie pseudo-algebra associated to the closure $\overline{G}.$
\begin{defi}
The Lie pseudo-algebra associated to the closed pseudo-group $\overline{G}$ is the collection $\mathfrak{G}=\left(\mathfrak{G}(U)\right)_{U}$ (where $U$ runs over all open subsets of $\mathbb{B}^n$) where $\mathfrak{G}(U)$ is the set of holomorphic vector fields $X$ defined on $U$ whose correspondent real pseudo-flow $\varphi^t_X:U_t\to V_t$ (with $U_t, V_t\subset U$ obtained by integration of $X$) is contained completely in $\overline{G}$. Here, $t$ is some small real number.    
\end{defi}
\begin{rem}
    In this paper we will we will slightly abuse the notation and consider Lie pseudo-algebras for pseudo-groups on $\B^2(P)$ for some $P\in\C^2$ (not necessarily the origin) this would be equivalent to conjugating the pseudo-group by a translation, and thus the pseudo-flow of the vector fields.
\end{rem}

We now list some sufficient conditions ensuring that the Lie pseudo-algebra corresponding to the pseudo-group $G$, generated by some given choices of local biholomorphisms of the unit ball $\B^n$, is non-trivial. These results by \cite{RebeloLoray} are presented in the form of a lemma and a corollary, which assume that the pseudo-group contains a linear map with a contraction property, together with a sequence of maps that exhibit locally non-discrete behavior. Under these hypotheses, we can upgrade the sequence in $G$ exhibiting local non-discrete behavior to a sequence of affine maps in the closure $\overline{G}$ converging non-trivially to the identity, moreover, $\overline{G}$ will admit a non-trivial Lie pseudo-algebra.

\begin{lemma}\cite[4.0]{RebeloLoray}\label{Lemma 4.0 Rebelo}
 Let $A$ be a diagonal matrix with eigenvalues $\left\{\lambda_i\right\}_{i=1}^n$ satisfying the condition: $0<\left|\lambda_n\right|^2<\left|\lambda_1\right|\leq \left|\lambda_2\right|\leq \dots\leq \left|\lambda_n\right|<1$ and $h_k:\mathbb{B}^n_{1/2}\hookrightarrow \C^n$  be a sequence of holomorphic maps converging uniformly to $Id$. Let $G$ be the pseudo-group $\langle A, h_1, h_2,\dots \rangle$ on $\B^n$. Suppose one of the following conditions hold:
 \begin{itemize}
     \item[(i)] $\forall k\in\N$ $h_k(0)\neq 0.$
     \item[(ii)] $\forall k\in\N$ $h_k(0)=0$ and $D_0h_k$ is not a lower triangular matrix. Also, $\left|\lambda_1\right|<\dots< \left|\lambda_n\right|.$

 \end{itemize}
      Then for any $\epsilon>0$ there is an affine map $h_{\infty}:\mathbb{B}^n_{1/2}\hookrightarrow \C^n$ inside $\overline{G}$ which is $\epsilon$-close to $Id$ but not a lower triangular matrix. This map is approximated by the sequence $A^{-N_k}\circ h_k\circ A^{N_k}$ where $N_k\in\N$ is a sufficiently large natural natural number possibly depending on $k$.
\end{lemma}
\begin{coro}\cite[4.2]{RebeloLoray}\label{coro: 4.2 Rebelo}
 Let $A$ and $(h_k)_{k\in\N}$ as in \cref{Lemma 4.0 Rebelo}. Then there exists a non-trivial affine vector field $X\in\frak{G}(\mathbb{B}^n)$ in the Lie pseudo-algebra of the closure $\overline{G}.$ Moreover, $X$ has strictly upper triangular linear part.
\end{coro}
Our goal is to apply this corollary to pseudo-groups generated by H\'enon type maps. There are other sufficient conditions in \cite{RebeloLoray} that can be applied to the linear terms  of the generators of a pseudo-group to conclude the non-triviality of the Lie pseudo-algebra. This simplifies quite a bit the  computations. One example of such results is the following proposition:
\begin{propo}\cite[4.4]{RebeloLoray}\label{Prop: 4.4 rebelo Loray}
Let $\epsilon_4 > 0$ and matrices $A, B \in GL(n,\C)$ be $\epsilon_4$-close to the identity $I$ which satisfy:
\begin{itemize}
    \item A is diagonal with eigenvalues satisfying $0<\left|\lambda_n\right|^2<\left|\lambda_1\right|<\dots< \left|\lambda_n\right|<1.$
    \item $B$ is not lower triangular.
\end{itemize} 
If $\epsilon_4>0$ is sufficiently small, then the pseudo-group $G$ generated on a neighborhood of
0 by mappings $f, g \in Diff(\C^n , 0)$ whose respective linear parts are $A$ and $B$ has
non-trivial Lie algebra $\frak{G}$. Precisely, $\frak{G}(\B^n_{r})$ contains a vector field $X$ whose linear
part is not lower triangular  for some ball $r > 0$.
\end{propo}

\section{Minimality on some ball induced by two H\'enon maps}\label{sec: Minimality on some ball}

\subsection{Local Non-Discrete behavior for some groups generated by H\'enon maps}\label{SEC: Local Non-Discrete for Henon}This section aims to prove that, up to removing a finite number of real analytic subvarieties, groups (and pseudo-groups) generated by two H\'enon maps that are close enough (uniformly on a ball) present local non-discrete behavior on an open subset of that ball. It is well-known (c.f. \cref{Lemma Lamy geodesics} and its corollaries in \cite{lamy2000automorphismes}) that  if $\Gamma=\langle h_1,h_2\rangle$ is a group generated by two generic H\'enon maps then $\Gamma$ is non-elementary. The following result gives a simple requirement for two H\' enon maps of the form $h_i(x,y)=(y,P_i(y)-\delta_ix)$ with $\deg(P_i)=2$ and $\delta_i\in \C\setminus\{0\}$ (with $i=1,2$) to have $\langle h_1^2, h_2^2\rangle\cong \Z*\Z$, i.e. $\langle h_1^2,h_2^2\rangle$ is non-elementary.   

\begin{lemma}\label{lemma: Generic nonelementary}
    Let $h_1(x,y)=(y,a_2y^2+a_1y+a_0-\delta_1x)$ and $h_2(x,y)=(y, b_2y^2+b_1y+b_0-\delta_2 x)$ be two  (generalized) H\'enon maps. Then generically we have that the group $\Gamma=\langle h_1,h_2\rangle$ is non-elementary. Moreover, by deleting the subvariety $\{\delta_1 b_2=\delta_2 a_2\}$ to the set of parameters $(a_0,a_1,a_2,\delta_1,b_0,b_1,b_2,\delta_2)$ we obtain $\langle h_1^2,h_2^2\rangle\cong \F_2$.
\end{lemma}
\begin{proof}
    Notice that we can write $h_1(x,y)=(y,x)\circ(a_2y^2+a_1y+a_0-\delta_1 x,y)=a\circ e$ and $h_2(x,y)=(y,x)\circ(b_2y^2+b_1y+b_0-\delta_2 x,y
    )=a\circ\hat{e}$ where $e,\hat{e}\in E\setminus A$. 
     Notice that if we further require that $\hat{e}\circ e^{-1}\notin A$ then their geodesics $\operatorname{Geo}(h_1)$ and $\operatorname{Geo}(h_2)$ in the Bass-Serre tree intersect as shown in Figure~\ref{fig:my_diagram}.

    \begin{figure}[htbp]
    \centering
   \tikzset{every picture/.style={line width=0.75pt}} 

\begin{tikzpicture}[x=0.75pt,y=0.75pt,yscale=-1,xscale=1]

\draw [color={rgb, 255:red, 208; green, 2; blue, 27 }  ,draw opacity=1 ]   (307.19,128.74) -- (386.76,127.68) ;
\draw [shift={(386.76,127.68)}, rotate = 359.24] [color={rgb, 255:red, 208; green, 2; blue, 27 }  ,draw opacity=1 ][fill={rgb, 255:red, 208; green, 2; blue, 27 }  ,fill opacity=1 ][line width=0.75]      (0, 0) circle [x radius= 3.35, y radius= 3.35]   ;
\draw [shift={(307.19,128.74)}, rotate = 359.24] [color={rgb, 255:red, 208; green, 2; blue, 27 }  ,draw opacity=1 ][fill={rgb, 255:red, 208; green, 2; blue, 27 }  ,fill opacity=1 ][line width=0.75]      (0, 0) circle [x radius= 3.35, y radius= 3.35]   ;
\draw [color={rgb, 255:red, 208; green, 2; blue, 27 }  ,draw opacity=1 ]   (307.19,128.74) -- (248.84,211.69) ;
\draw [shift={(248.84,211.69)}, rotate = 125.12] [color={rgb, 255:red, 208; green, 2; blue, 27 }  ,draw opacity=1 ][fill={rgb, 255:red, 208; green, 2; blue, 27 }  ,fill opacity=1 ][line width=0.75]      (0, 0) circle [x radius= 3.35, y radius= 3.35]   ;
\draw [shift={(307.19,128.74)}, rotate = 125.12] [color={rgb, 255:red, 208; green, 2; blue, 27 }  ,draw opacity=1 ][fill={rgb, 255:red, 208; green, 2; blue, 27 }  ,fill opacity=1 ][line width=0.75]      (0, 0) circle [x radius= 3.35, y radius= 3.35]   ;
\draw [color={rgb, 255:red, 59; green, 137; blue, 228 }  ,draw opacity=1 ]   (236.11,89.88) -- (307.19,128.74) ;
\draw [shift={(307.19,128.74)}, rotate = 28.66] [color={rgb, 255:red, 59; green, 137; blue, 228 }  ,draw opacity=1 ][fill={rgb, 255:red, 59; green, 137; blue, 228 }  ,fill opacity=1 ][line width=0.75]      (0, 0) circle [x radius= 3.35, y radius= 3.35]   ;
\draw [shift={(236.11,89.88)}, rotate = 28.66] [color={rgb, 255:red, 59; green, 137; blue, 228 }  ,draw opacity=1 ][fill={rgb, 255:red, 59; green, 137; blue, 228 }  ,fill opacity=1 ][line width=0.75]      (0, 0) circle [x radius= 3.35, y radius= 3.35]   ;
\draw [color={rgb, 255:red, 208; green, 2; blue, 27 }  ,draw opacity=1 ]   (248.84,211.69) -- (186.24,250.55) ;
\draw [shift={(186.24,250.55)}, rotate = 148.17] [color={rgb, 255:red, 208; green, 2; blue, 27 }  ,draw opacity=1 ][fill={rgb, 255:red, 208; green, 2; blue, 27 }  ,fill opacity=1 ][line width=0.75]      (0, 0) circle [x radius= 3.35, y radius= 3.35]   ;
\draw [shift={(248.84,211.69)}, rotate = 148.17] [color={rgb, 255:red, 208; green, 2; blue, 27 }  ,draw opacity=1 ][fill={rgb, 255:red, 208; green, 2; blue, 27 }  ,fill opacity=1 ][line width=0.75]      (0, 0) circle [x radius= 3.35, y radius= 3.35]   ;
\draw [color={rgb, 255:red, 208; green, 2; blue, 27 }  ,draw opacity=1 ]   (122.58,255.8) -- (186.24,250.55) ;
\draw [color={rgb, 255:red, 74; green, 144; blue, 226 }  ,draw opacity=1 ]   (236.11,89.88) -- (162.9,125.58) ;
\draw [shift={(162.9,125.58)}, rotate = 154] [color={rgb, 255:red, 74; green, 144; blue, 226 }  ,draw opacity=1 ][fill={rgb, 255:red, 74; green, 144; blue, 226 }  ,fill opacity=1 ][line width=0.75]      (0, 0) circle [x radius= 3.35, y radius= 3.35]   ;
\draw [color={rgb, 255:red, 74; green, 144; blue, 226 }  ,draw opacity=1 ]   (124.71,127.68) -- (162.9,125.58) ;
\draw [color={rgb, 255:red, 74; green, 144; blue, 226 }  ,draw opacity=1 ]   (307.19,128.74) -- (386.76,127.68) ;
\draw [color={rgb, 255:red, 208; green, 2; blue, 27 }  ,draw opacity=1 ]   (386.76,127.68) -- (452.54,115.08) ;
\draw [shift={(452.54,115.08)}, rotate = 349.16] [color={rgb, 255:red, 208; green, 2; blue, 27 }  ,draw opacity=1 ][fill={rgb, 255:red, 208; green, 2; blue, 27 }  ,fill opacity=1 ][line width=0.75]      (0, 0) circle [x radius= 3.35, y radius= 3.35]   ;
\draw [color={rgb, 255:red, 74; green, 144; blue, 226 }  ,draw opacity=1 ]   (386.76,127.68) -- (452.54,115.08) ;
\draw [color={rgb, 255:red, 208; green, 2; blue, 27 }  ,draw opacity=1 ]   (452.54,115.08) -- (470.58,43.68) ;
\draw [shift={(470.58,43.68)}, rotate = 284.18] [color={rgb, 255:red, 208; green, 2; blue, 27 }  ,draw opacity=1 ][fill={rgb, 255:red, 208; green, 2; blue, 27 }  ,fill opacity=1 ][line width=0.75]      (0, 0) circle [x radius= 3.35, y radius= 3.35]   ;
\draw [color={rgb, 255:red, 74; green, 144; blue, 226 }  ,draw opacity=1 ]   (452.54,115.08) -- (526.81,127.68) ;
\draw [shift={(526.81,127.68)}, rotate = 9.63] [color={rgb, 255:red, 74; green, 144; blue, 226 }  ,draw opacity=1 ][fill={rgb, 255:red, 74; green, 144; blue, 226 }  ,fill opacity=1 ][line width=0.75]      (0, 0) circle [x radius= 3.35, y radius= 3.35]   ;

\draw (257.39,210.44) node [anchor=north west][inner sep=0.75pt]    {$e^{-1} A$};
\draw (291.04,103.28) node [anchor=north west][inner sep=0.75pt]    {$\mbox{Id}E$};
\draw (383.4,102.23) node [anchor=north west][inner sep=0.75pt]    {$\mbox{Id}A$};
\draw (224.5,57.28) node [anchor=north west][inner sep=0.75pt]    {$\hat{e}^{-1} A$};
\draw (161.64,260.85) node [anchor=north west][inner sep=0.75pt]    {$e^{-1} aE=h_1^{-1} E$};
\draw (96.85,244) node [anchor=north west][inner sep=0.75pt]    {$\dotsc $};
\draw (120.24,136.04) node [anchor=north west][inner sep=0.75pt]    {$\hat{e}^{-1} aE=h_2^{-1} E$};
\draw (98.98,115.88) node [anchor=north west][inner sep=0.75pt]    {$\dotsc $};
\draw (443.6,123.24) node [anchor=north west][inner sep=0.75pt]    {$aE$};
\draw (381.56,37.13) node [anchor=north west][inner sep=0.75pt]    {$aeA=h_1A$};
\draw (487.92,20.76) node [anchor=north west][inner sep=0.75pt]  [rotate=-106.47]  {$\dotsc $};
\draw (550.78,135.68) node [anchor=north west][inner sep=0.75pt]  [rotate=-177.16]  {$\dotsc $};
\draw (489.74,140.09) node [anchor=north west][inner sep=0.75pt]    {$a\hat{e} A=h_2A$};
\node[
        anchor=north west, 
        text width=6cm,        
        font=\footnotesize,    
        text=black              
    ] at (current bounding box.south west) {In red: $\operatorname{Geo}(h_1)$,  in blue: $\operatorname{Geo}(h_2)$.};

\end{tikzpicture}
 \caption{Local picture of $\operatorname{Geo}(h_1)\cap\operatorname{Geo}(h_2)$}
    \label{fig:my_diagram} 
\end{figure}
In other words, $\operatorname{Geo}(h_1)\cap\operatorname{Geo}(h_2)$ is exactly the path $\mbox{Id} E-\mbox{Id}A-aE$.  Because of \cref{Lemma Lamy geodesics} as the intersection of both geodesics is a path of length 2 and $\ell(h_1)=2=\ell(h_2)$ then $\langle h_1^2,h_2^2\rangle\leq \Gamma$ is isomorphic to the free group in two generators. Notice that is enough to require $b_2\neq \frac{\delta_2}{\delta_1} a_2$ to obtain that $\hat{e}e^{-1}\notin A$ (as the first coordinate of the map has quadratic terms), so we have the result.

\end{proof}
\begin{rem}\label{rem: Close perturbation gives easy access Free group}
    Notice that this lemma gives us a simple condition to verify if the group $\langle h_1, h_2\rangle$ contains a copy of $\mathbb{F}_2$. Notice also, that we can require for the parameters $(\delta_1, a_2,a_1,a_0)$ of $h_1$ and $(\delta_2, b_2,b_1,b_0)$ of $h_2$ to be as close as we want to their counterpart (effectively making $h_1$ and $h_2$ small perturbations of each other)  and so long as $\delta_1b_2\neq \delta_2 a_2$  we will still have $\langle h_1^2,h_2^2\rangle\cong \F_2$.  \end{rem}
The following is a generalization of \cref{lemma: Generic nonelementary} to pairs of generalized H\'enon maps of the same degree. 
\begin{coro}\label{Coro: generic non-elementary}
    Let $h_1(x,y)=(y,P(y)-\delta_1 x)$ and $h_2(x,y)=(y,Q(y)-\delta_2x)$ be two generalized H\'enon maps with $\deg(P)=\deg(Q)=d\geq 2$. Then if we delete the subvariety $\{\delta_1b_d=\delta_2a_d\}$ to the set of parameter coefficients of the maps $h_1$ and $h_2$ (where $a_d$ and $b_d$ are the leading coefficients of $P$ and $Q$ respectively) we obtain $\langle h_1^2,h_2^2\rangle\cong \F_2$. 
\end{coro}
\begin{proof}
    Notice that the maps can be written as $h_1(x,y)=a\circ e$ and $h_2(x,y)=a\circ\hat{e}$ where $a(x,y)=(y,x)$ and $e,\hat{e}\in E\setminus A$. So, the picture of the intersection $\operatorname{Geo}(h_1)\cap\operatorname{Geo}(h_2)$ is essentially that of \cref{fig:my_diagram} granted that $\hat{e} e^{-1}\notin A$. Similarly as before, it is enough to require that $\delta_1b_d\neq \delta_2a_d$ to guarantee that the map $\hat{e}e^{-1}$ is not affine.
\end{proof}
The following result uses \cref{lemma: Generic nonelementary} and the observation on \cref{rem: Close perturbation gives easy access Free group} to show that we can recover local non-discrete behavior for the group generated by two generalized H\'enon maps (of the degree $2$) whose parameters are close to each other.

\begin{theo}\label{Theo: 1}
    Let $h_1(x,y)=(y,a_1y^2+a_2y+a_3-a_4 x)$ and $h_2(x,y)=(y,\tilde{a}_1y^2+\tilde{a}_2y+\tilde{a}_3-\tilde{a}_4 x)$ be two  (generalized) H\'enon maps of degree 2. Given $P\in\C^2$ and $r>0$, there exists some $\delta=\delta(r,P)>0$ such that if $0\leq \left |a_i-\tilde{a}_i \right |<\delta$ for all $1\leq i\leq 4$ then we have that generically $\langle h_1^2,h_2^2\rangle\cong \F_2$ and $\Gamma=\langle h_1,h_2\rangle$ is locally non-discrete in $\B^2_{r/2}(P).$
\end{theo}
\begin{proof}
Note that at the moment we do not required $P$ to be a fixed point of any of the maps. Given $\epsilon>0$, clearly there is some $\delta>0$ depending on $\epsilon$ such that if the distances $\left |a_i-\tilde{a}_i \right |<\delta$ for $i=1,2,3,4$ then we have $\left\|h_1-h_2\right\|_{\B^2_r(P)}<\epsilon$. Pick $\epsilon=\epsilon(r,P)>0$ small enough so that having $\left\|h_1-h_2\right\|_{\B^2_r(P)}<\epsilon$ implies that the maps $f:=h_1^2\circ h_2^{-2}$ and $g:=h_1^{-2}\circ h_2^2$ (up to a homothety and a change of variable so $P=(0,0)$) fulfill the hypotheses of \cref{coro: Ghys} (cf. the version of Ghys's corollary that appears on \cite[8.1]{Rebelo/Roeder}). Then we can follow Ghys's recipe to generate a sequence $(\hat{h}_k)_{k\in\N}\subset \langle f,g\rangle\leq \Gamma$ that converges to the Identity map uniformly in compact subsets of $\B^2_{r/2}(P)$, just choose each $\hat{h}_k\in S_k$ for each $k\in\N$. Then as in \cref{lemma: Generic nonelementary} is enough to delete the variety $\{a_4\tilde{a}_1=\tilde{a}_4a_1\}$ to the set of parameters to guarantee the local non-discreteness in $\B^2_{r/2}(P)$ because the sequence $(\hat{h}_k)_{k\in\N}$ will not be eventually the Identity as $\langle h_1^2, h_2^2\rangle$ (and also $\langle f,g\rangle$) is isomorphic to $\F_2$. So, let $\delta=\delta(\epsilon)$ for $\epsilon=\epsilon(r,P)$ and the proof is done.
\end{proof}
Observe that, much as in the previous case, we can generalize this conclusion to a pair of generalized H\' enon maps $h_1$ and $h_2$ of the same degree $d$, by generically producing an “early”  free group $\langle h_1^2,h_2^2\rangle$  using \cref{Coro: generic non-elementary} and controlling the uniform distance of the maps $f:=h_1^2\circ h_2^{-2}$ and $g:=h_1^{-2}\circ h_2^2$ with the Identity on the ball via the distance of the correspondent coefficients of $h_1$ and $h_2$. Thus, 
\begin{coro}\label{coro: Theo 1}
Let $h_1(x,y)=\left(y,P_1(y)-\delta_1 x\right)$ and $h_2(x,y)=\left(y,P_2(y)-\delta_2 x\right)$ be two  (generalized) H\'enon maps of the same degree. Given $P\in\C^2$ and $r>0$, there exists some $\delta=\delta(r,P)>0$ such that if the correspondent coefficients of $P_1$ and $P_2$ are within $\delta$ from each other and $0\leq \left |\delta_1-\delta_2 \right |<\delta$ then we have that (up to deleting a subvariety to the parameter space) $\langle h_1^2,h_2^2\rangle\cong \F_2$ and $\Gamma=\langle h_1,h_2\rangle$ is locally non-discrete in $\B^2_{r/2}(P).$
    
\end{coro}

\subsection{Existence of vector fields in the pseudo-algebra generated by two H\'enon maps}\label{SEC: 3.2 Existence of vector fields}
On this section we want to use the local non-discreteness property of \cref{Theo: 1} for the group $\Gamma=\langle h_1, h_2\rangle$ to show that the pseudo-group $G$ generated by $h_1$ and $h_2$ (on some ball $\B^2_r(P)$) has non-trivial Lie pseudo-algebra. We will also make some preparation to prove that generically there are actually several vector fields in the Lie pseudo-algebra.
The main theorem of this section is the following: 
\begin{theo}\label{theo: New Theorem suggested by Roeder}
Let $h_1$ be a generalized H\'enon map of degree $d$ fixing a point $P$. Then there exists an open subset $U(h_1)$ of $(\C\setminus\{0\})^2\times \C^d$ with the parameters of $h_1$ on its boundary and such that if $h_2$ is a generalized H\'enon map of degree $d$ with its parameters on $U(h_1)$ then:
\begin{enumerate}
    \item[(i)]There exists $1\geq r>0$ such that pseudo-group generated by $h_1$ and $h_2$ on the $\B^2(P)$ has a non-trivial vector field $X$ in some ball $\B^2_r$ in its induced Lie pseudo-algebra. 
    \item[(ii)]There is a map $f\in\langle h_1, h_2\rangle$ with a fixed point $P'$ near $P$.
    \item[(iii)] f is holomorphically linearizable locally at $P'$ with linear part $A=D_{P'}f$ with eigenvalues $\lambda_1$ and $\lambda_2$ having the property $0<\left|\lambda_2\right|^2<\left|\lambda_1\right|\leq\left|\lambda_2\right|<1.$

\end{enumerate}
\end{theo}
The proof of \cref{theo: New Theorem suggested by Roeder} is quite involved so rather than proving it all at once we will build it up little by little on this section. The first step towards this construction is the following lemma:

\begin{lemma}\label{Lemma: Roland}
  Let $h_1(x,y)=(y, a_dy^d+\dots+a_2y^2+a_1y-\delta x)$ be a generalized H\'enon map, let $\epsilon>0$ and let $(\tilde{\delta},(b_j)_{d\geq j\geq 0})$ be variable parameters. If $$ A = \begin{bmatrix} \frac{(\delta+a_1b_1-a_1^2)\tilde{\delta}}{\delta^2} & \frac{(a_1\tilde{\delta}-b_1\delta)+(a_1^2b_1-a_1b_1^2)}{\delta^2} \\ \frac{\tilde{\delta}(b_1-a_1)}{\delta} & \frac{\tilde{\delta}+(a_1b_1-b_1^2)}{\delta} \end{bmatrix},$$ and if $\lambda_1, \lambda_2$ denote the eigenvalues of $A$ then the set:
  \begin{equation}\label{eq: open set U}
    U_{d,\epsilon}(h_1):=\left\{(\tilde{\delta},(b_j)_{d\geq j\geq 0}):\left|\delta-\tilde{\delta}\right|<\epsilon, \left|a_j-b_j\right|<\epsilon, 0<\left|\lambda_2\right|^2<\left|\lambda_1\right|\leq \left|\lambda_2\right|<1 \right\}
    \end{equation}
is a non-empty open set of $(\C\setminus\{0\})^2\times \C^d$ such that for every $h_2(x,y)=(y, b_dy^d+\dots+b_1y+b_0-\tilde{\delta} x)$ with parameters in $U_{d,\epsilon}$ that fixes the origin the linear part of the map $f=h_1^{-2}\circ h_2^2$ is given by the matrix $A$.
\end{lemma}
\begin{proof}
  As the parameters of $h_1$ are fixed then $U_{d,\epsilon}(h_1)$ is clearly an open set as the matrix $A$ has polynomial coefficients in the variables $(\tilde{\delta},(b_j)_{d\geq j\geq 0})$. We claim that it is not empty. Indeed, fix $0<\alpha<\frac{1}{2}$ (possibly depending on $\epsilon$) and consider the parameters \begin{equation}\label{Eq: good parameters}
          (\tilde{\delta},(b_j)_{d\geq j\geq 0})=\left(\delta(1-\alpha), a_d, a_{d-1},\dots,a_2,\frac{a_1(2-\alpha)+a_1\sqrt{(2-\alpha)^2-4(1-\alpha)}}{2},0 \right).
      \end{equation} 
      Notice that up to reducing $\alpha=\alpha(\epsilon)$ we have that the parameters $(\tilde{\delta},(b_j)_{d\geq j\geq 0})$ of \eqref{Eq: good parameters} are such that $\left|\delta-\tilde{\delta}\right|<\epsilon$ , $\left|a_j-b_j\right|<\epsilon$ for each $j=0,1,\dots d$. Now, it's a straightforward computation that the characteristic polynomial of $A$ in the hypothesis is: 
      \begin{equation*}
          p(\lambda) = \lambda^2 - \frac{2\delta\tilde{\delta} + (a_1 - b_1)(b_1\delta - a_1\tilde{\delta})}{\delta^2}\lambda + \frac{\tilde{\delta}^2}{\delta^2}    \end{equation*}
          and if we plug in the parameters of \cref{Eq: good parameters} into this characteristic polynomial we obtain
          \begin{equation*}
              P(\lambda)=(\lambda-(1-\alpha))^2
          \end{equation*} 
          and hence, up to picking $\alpha$ small enough we also have that the eigenvalues of $A$ (for these particular parameters) have the property:
          \begin{equation*}
              0<\left|\lambda_2\right|^2<\left|\lambda_1\right|\leq \left|\lambda_2\right|<1.
          \end{equation*}
    In other words, we have shown $U_d(h_1)\neq \emptyset.$ For the second part let $h_1$, $h_2$ be generalized H\'enon maps of degree $d$ with parameters $(\delta,(a_j)_{d\geq j\geq 1},0)$ and $(\tilde{\delta},(b_j)_{d\geq j\geq 1},0)$  respectively (since we set $b_0=0$ both maps fix the origin). Write $h_1(x,y)=(y, P(y)-\delta x)$ and $h_2(x,y)=(y, Q(y)-\tilde{\delta}x)$ (to simplify notation) where $P, Q\in \C[y]$ are of degree $d$ and $P(0)=0=Q(0)$. Then 
  \begin{align*}
      h_2^2(x,y)=\left(Q(y)-\tilde{\delta}x,Q\left(Q(y)-\tilde{\delta}x\right)-\tilde{\delta y}\right)\\
      h_1^{-2}(x,y)=\frac{1}{\delta}\left(P\left(\frac{P(x)-y}{\delta}\right)-x, P(x)-y\right).
  \end{align*}
  Thus, as both $P$ and $Q$ have no constant terms we have: $D_0h_1^{-2}=\begin{pmatrix}
  \frac{a_1^2-\delta}{\delta^2} & -\frac{a_1}{\delta^2} \\
  \frac{a_1}{\delta} & \frac{-1}{\delta}\end{pmatrix}$ and $D_0h_2^2=\begin{pmatrix}
  -\tilde{\delta} & b_1 \\
  -b_1\tilde{\delta} & b_1^2-\tilde{\delta}
\end{pmatrix}.
$ Therefore, because of the chain rule their product is the matrix $A$, we have the result.
\end{proof}
Let us verify that we can induce a non-trivial vector field in the Lie pseudo-algebra for the special case when both $h_1$ and $h_2$ fix the origin. So, we have:

\begin{propo}\label{Propo: A}
Let $h_1(x,y)=(y, P_1(y)-\delta_1x)$ be a generalized H\'enon map of degree $d$  fixing the origin.  Let $U_{d,\delta}(h_1)\subset (\C\setminus\{0\})^2\times \C^d$ be the open set defined in \cref{Lemma: Roland}. There exists some $\epsilon_0>0$ and a finite union of real-analytic subvarieties $\mathcal{A}$ such that if $h_2$ is a generalized H\'enon map of degree $d$ fixing the origin and with coefficients of in $U_{d,\delta}(h_1)\setminus \mathcal{A}$, then the pseudo-group $G$ generated by $h_1$ and $h_2$ on the unit ball has a non-trivial vector field $X$ in some ball $\B^2_r$ in its induced Lie pseudo-algebra.   
\end{propo}
\begin{proof}
  \cref{Coro: generic non-elementary} prescribes some hypersurface to be removed from $U_{d,\delta}(h_1)$ to obtain $\langle h_1^2,h_2^2\rangle$ isomorphic to $\F_2$. Consider the maps $f=h_1^{-2}\circ h_2^2$ and $g=h_1^{2}\circ h_2^{-2}$, and let $A=D_0f$ and $B=D_0g$. 
Because of \cref{coro: Theo 1} there is some $\epsilon_0=\epsilon_0(1,(0,0))>0$ such that if the parameters of $h_2$ are $\epsilon_0$-close to the corresponding parameters of $h_1$  the group $\Gamma=\langle h_1,h_2\rangle$ (and hence the pseudo-group $G$) is locally non-discrete in $\B^2_{1/2}.$ Notice that the maps $f$ and $g$ are within an uniform distance of $\frac{1}{32}$ from the identity map on $\B^2$, up to further reduce the distance of the coefficients (i.e. up to reducing $\epsilon_0$) we can assume that $\left\|f-\mbox{Id}\right\|_{\B^2},\left\|g-\mbox{Id}\right\|_{\B^2}<\epsilon_3$ (where $\epsilon_3$ is defined as in \cite[3.3]{RebeloLoray}), similarly we can suppose that $A$ and $B$ are within $\epsilon_4$ of the identity matrix. If we further require that the eigenvalues $\lambda_1$ and $\lambda_2$ of the matrix $A$ have the contraction condition: $0<\left|\lambda_2\right|^2<\left|\lambda_1\right|\leq \left|\lambda_2\right|<1$, and has the condition $(*)$ required by \cite[Lemma 3.5] {RebeloLoray} (up to reducing $\epsilon_0$ making $\lambda_1, \lambda_2$ effectively closer to 1). Then we have that $f$ is linearizable by a holomorphic embedding $\Phi:\B^2\hookrightarrow \B^2$ fixing the origin. Let $U_{d,\delta}(h_1)$ be the non-empty open set defined in \cref{Lemma: Roland} and define $U_d$ by
\begin{equation}\label{eq: open set U}
    U_d(h_1):=U_{d,\epsilon_0}(h_1)\setminus\left(\{\lambda_1=\lambda_2\} \cup \{\delta_1b_d=\tilde{\delta}a_d\}\right).
\end{equation}
Given then some $h_2$ with coefficients in $U_d(h_1)$ because of our considerations above we have a pseudo-group $G$ containing a linearizable map $f$ with $D_0f=A$ a diagonalizable matrix with a contraction condition and  $\Gamma$ together with $G$ having a sequence $(\hat{h}_k)_k$ showing local non-discrete behavior. For simplicity, assume $f$ is the linear map given by the matrix $A$ and let $\hat{A}=P^{-1}AP$ be the diagonalization of $A$ and let $\hat{B}=P^{-1}BP.$ Let $v_1,v_2$ to be a basis of eigenvectors of $A$ for eigenvalues $\lambda_1,\lambda_2$ respectively. As in the proof that \cite{RebeloLoray} gives for \cref{Prop: 4.4 rebelo Loray},  we can upgrade the sequence $(\hat{h}_k)_k$ showing local non-discrete behavior to a sequence $(g_k)_k$ (defined in $\C^2$ with coordinates $\{v_1,v_2\}$) showing local non-discrete behavior for the pseudo-group $h^{-1}Gh$ (where $h$ is the change of coordinates) with the extra property that for all $k\in\N$ we have that $D_0h_k$ is non-lower triangular, so long as $\hat{B}$ is non-lower triangular. If $\hat{A}=\begin{bmatrix}
    \lambda_1&0\\
    0&\lambda_2
\end{bmatrix}$ then this is equivalent to require for $v_2$ to be not an eigenvector of $B$. By a straightforward computation the eigenvalues of $B$ are $\mu_1=\lambda_1\cdot\frac{\delta_1^2}{\delta_2^2}$ and $\mu_2=\lambda_2\cdot\frac{\delta_1^2}{\delta_2^2}$. Thus, on $U_d\setminus\{(b_i)_i:\delta_2^2Bv_2=\lambda_j\delta_1^2v_2\}_{j=1,2}$, we have the result because of \cref{coro: 4.2 Rebelo}. As a last remark, notice also that we only erased finally many subvarieties from $U_d$.  
\end{proof}
\begin{rem}
    Notice this open set depends on the parameters of $H$. Sometimes we will also use the notation $U_d(H)$ to specify the map/parameters or simply $U_d$ when it is clear from the context to which map we are referring to.
\end{rem}
Clearly, if $h_1$ and $h_2$ share a common fixed point $P$ up to a diffeomorphic change of variable $\varphi: \B^2\to \B^2(P)$ then there is there is an open set $U_{d,P}$ (which is just the conjugation of the set $U_d(\varphi^{-1}\circ h_1\circ \varphi)$ under the translation $\varphi$) of the coefficient space such that if the coefficients of  $h_2$ are on $U_{d,P}(h_1)$ we have that the pseudo-group generated by $h_1$ and $h_2$ (up to conjugation by this translation) has a non-trivial vector field $X$. Hence, 
\begin{coro}\label{coro: of Propo A fixed point P]}
Let $h_1$ be a generalized H\'enon map of degree $d$ fixing a point $P\in\C^2$. There is a non-empty open set $U_{d,P}(h_1)\subset (\C\setminus\{0\})^2\times \C^d$ of the parameter space with the coefficients of $h_1$ on its boundary such that if the parameters of $h_2$ are in $U_{d,P}(h_1)$ and $h_2$ also fixes $P$ then the pseudo-group generated by  $h_1$ and $h_2$ on the unit ball has a non-trivial vector field $X$ in some ball $\B^2_r(P)$.
\end{coro}

We want to extend \cref{Propo: A} to a pair of H\'enon maps that do not necessarily share a fixed point. For that we need the following result of \cite{RebeloLoray}:
\begin{propo}\label{Prop. 2.0 RL}\cite[Proposition 2.0]{RebeloLoray}
There exists a constant $\epsilon_2>0$ such that for any $0<\left|\lambda\right|<1$ satisfying $\left|\lambda-1\right|<\epsilon_2$  then there exists some $\epsilon_\lambda>0$  having the following property: If $f_0(\mathbf{z}):=\lambda \mathbf{z}$ and $g_0(\mathbf{z})=\mathbf{z}$ is the identity on the ball $\B^n$ and $f$ and $g$ are maps such that $\left\|f-f_0\right\|_{\B^n}<\epsilon_\lambda$ ,$\left\|g-g_0\right\|_{\B^n}<\epsilon_{\lambda}$ and $f$ and $g$ have no fixed points in common on $\B^n$, then $f$ and $g$ generate a pseudo-group $G$ whose Lie algebra
contains a non-trivial vector field $X\in\frak{G}(\B^n).$ 

\end{propo}
Now, we are ready to generalize \cref{Propo: A}:
\begin{theo}\label{Theorem: AA}
 Let $P\in \C^2$ and let $h_1$ be a generalized H\'enon map of degree $d\geq 2$  such that $h_1$ fixes $P$. There exist some $\epsilon_1=\epsilon_1(P)>0$ such that if $h_2$ is a generalized H\'enon map of degree $d$ which is a small perturbation of $h_1$ with the coefficients of the map $h_2$ in the open set $U_{d,P}(h_1)$ (defined in \cref{Propo: A,coro: of Propo A fixed point P]}) with each coefficient of $h_2$ within a distance smaller than $\epsilon_1$ of its correspondent coefficient of $h_1$, then the pseudo-group $G$ generated by $h_1$ and $h_2$ on $\B^2(P)$ has non-trivial Lie pseudo-algebra. Moreover, with coordinates centered at $P$, there is some non-empty open $V\subset\B^2$ and a vector field $X\in\frak{G}(V)$ with non-lower triangular linear part in its Lie pseudo-algebra.   
\end{theo}
\begin{proof}
  Without losing generality, again we can assume that $P=(0,0)$ and $h_1$ with parameters $(\delta_0,a_d,\dots, a_1,0)$. Let $h_2$ as in the hypothesis and with parameters $(\tilde{\delta}, b_d,\dots, b_1, b_0)$, we have two cases to consider: If $b_0=0$, then this result follows from \cref{Propo: A}. So, let's assume $b_0\neq 0$. Fix $0<\left|\lambda_0\right|<1$ satisfying $\left|\lambda_0-1\right|<\epsilon_2/4$ and let $H(x,y)=h_2(x,y)-(0,b_0)$. As $(\tilde{\delta}, b_d,\dots, b_1, b_0)\in U_d(h_1)$ notice that the matrix $A=D_0\left(h_1^{-2}\circ H^2\right)$ is diagonalizable and the map $\hat{f}=h_1^{-2}\circ H^2$ is linearizable close to the origin. As $\det(A)=\frac{\tilde{\delta}^2}{\delta_0^2}$, then up to picking $\delta\geq\delta_2>0$ (reducing the original $\delta$-distance of the coefficients in \cref{Propo: A}) the eigenvalues $\lambda_1$ and $\lambda_2$ will be close enough to $\lambda_0$ in norm so that $\hat{f}$ is an $\epsilon_{\lambda_0}/2$-perturbation of $f_0(z):=\lambda_0z$ in $\B^2$. Similarly, up to reducing again the distance of the coefficients we have that the map $g=h_1^2\circ h_2^{-2}$ is such that $\left\|g-\mbox{Id}\right\|_{\B^2}<\epsilon_{\lambda_0}.$ As $\left\|H-h_2\right\|_{\B^2}=\left|b_0\right|$, then up to controlling the norm of $c$ we have for $f=h_1^{-2}\circ h_2^2$ that   $\left\|f-\hat{f}\right\|_{\B^2}<\epsilon_{\lambda_0}/2$ (precise bounds are given in \cref{Propo: Big ball of attraction} and its proof on \cref{sec: appendix A}). Thus, $\left\|f-f_0\right\|_{\B^2},\left\|g-g_0\right\|_{\B^2}<\epsilon_{\lambda_0}$. Notice the maps $f$ and $g$ don't fix the origin, if they do not share any fixed point in $\B^2$ then \cref{Prop. 2.0 RL} gives us the result. If they do share some $P$ fixed for both $f$ and $g$ with $P\in \B^2\setminus\{0\}$ then up to a conjugation by an affine map $\varphi:\B^2\to \B^2_r(P)\subset\B^2$ sending the origin to $P$ we have a non-trivial vector field in the Lie pseudo-algebra of pseudo-group $\varphi^{-1}G\varphi$ similarly as in \cref{coro: of Propo A fixed point P]} (or \cref{Prop: 4.4 rebelo Loray}), which by conjugation (as $\B^2_r(P)\subset \B^2$) gives a non-trivial vector field $X\in \frak{G}(V)$ for $G$ for some $V\subset \B^2_r(P)$.
  \end{proof}
\begin{rem}
Notice that the vector field granted by \cref{Theorem: AA} $X\in \mathfrak{G}(V)$ has non-lower triangular linear part $X_1$, moreover in the case where $f$ and $g$ do not share any fixed point in $\B^2$ we have that $X_1$ is strictly upper triangular (see the proof of \cref{Prop. 2.0 RL} in \cite{RebeloLoray}).   
\end{rem}

The following Lemma follows a similar reasoning to that of the proof of \cref{Prop. 2.0 RL} proved by \cite{RebeloLoray}:
\begin{lemma}\label{Lemma: Fixed point Henan map}
 Let $P\in\C^2$, $0<\epsilon_1$, $h_1$ and $h_2$ be as in \cref{Theorem: AA}. If $f=h_1^{-2}\circ h_2^2$, then there exists a point $Q\in \B^2$ which is fixed under $f$. Moreover, $f$ is linearizable by a holomorphic embedding $\Phi:\B^2(Q)\hookrightarrow \B^2(Q)$ fixing $Q$.
\end{lemma}
\begin{proof}
    If both $h_1$ and $h_2$ fix $P$ this is clear by the construction of $U_d$. If $h_2(P)\neq P$ and $f(P)\neq P$, without losing generality (up to a translation) we can assume $P=(0,0)$, by hypothesis (just as in \cref{Theorem: AA}) $f$ is an $\epsilon_{\lambda_0}$ perturbation of $f_0(\mathbf{z})=\lambda_0 \mathbf{z}$ uniformly in $\B^2$. Then $f$ is a contraction of $\overline{\B^2}$. Hence, because of \textbf{Banach's fixed point Theorem } $f$ has a unique fixed point $Q\in \B^2\setminus\{0\}$. As both $f$ and $f_0$ are polynomial automorphisms of $\C^2$ (and their degree is fixed) then the solutions of $f(\mathbf{z})=\mathbf{z}$ vary continuously with respect to the distance of the coefficients (of $h_1$ and $h_2$), then (up to possibly reducing $\epsilon_1$)  we have $0<\left|Q\right|<<1$ and also $\|D_{Q}f-D_0f_0\|<<1$, as the derivatives vary holomorphically with respect to the distance of $Q$ to the origin (because holomorphic maps are smooth) which we can make closer to $0$ if necessary by taking $\epsilon_1$ smaller. In our case, this is easier to observe as $f\in \mbox{Aut}[\C^2]$ so it can be written as $f(x,y)=(f_1,f_2)$ with $f_1(x,y)=c_1+\tilde{\lambda_1}x+\omega_1y+O(|(x,y)|^2)$ and $f_2(x,y)=c_2+\tilde{\lambda_2}y+\omega_2x+O(|(x,y)|^2)$ where $\left|c_i\right|<<1$, $\left|\tilde{\lambda}_i-\lambda_0\right|<<1$ and $\left|\omega_i\right|<<1$. Then, clearly for a given $\epsilon>0$ up to reducing $\epsilon_1$ we have $\|D_{0}f-D_0f_0\|<\epsilon/2$ and by continuity $\|D_{Q}f-D_0f\|<\epsilon/2$. Hence, 
    \begin{equation*}
        \|D_{Q}f-D_0f_0\|\leq \|D_{Q}f-D_0f\|+\|D_{0}f-D_0f_0\|<\epsilon.
    \end{equation*}
    To show $f$ is linearizable note that because of the Cauchy estimates (same as in the proof of \cite[Prop. 2.0]{RebeloLoray}) any directional derivative of $f$ is such that: 
    \begin{equation}
\left|\|D_vf(Q)\|-\left|\lambda_0\right|\right|\leq\left|D_vf(Q)-\lambda_0v\right|\leq 2\left(\displaystyle\sup_{\|z-Q\|=\frac{1}{2}}\left|f(\mathbf{z})-\lambda_0 \mathbf{z}\right|\right)\leq 2\epsilon_{\lambda_0}.
    \end{equation}
    Thus, centered at $Q$ the map $f$ has the strong contraction property $(*)$ required by \cite[Lemma 3.5]{RebeloLoray} and hence is linearizable on a ball centered at $Q$.
\end{proof}
\begin{proof}[Proof of \cref{theo: New Theorem suggested by Roeder}]
Let $U(H)$ be $U_d(H)$ with distance $\epsilon_1$ as in \cref{Theorem: AA} and after deleting all the subvarieties we erased in our construction.
\begin{itemize}
\item[(i)] Follows from \cref{Theorem: AA} up to center coordinates at $P$.
    \item[(ii)] This is just \cref{Lemma: Fixed point Henan map}.
    \item[(iii)] Follows from \cref{Lemma: Fixed point Henan map}. 
\end{itemize} the proof is done.    
\end{proof}
\subsection{Existence of several vector fields and minimality}\label{SEC: several vector fields}
Using the machinery of \cite{RebeloLoray} we proved in  \cref{Theorem: AA} that two generalized H\'enon maps that are uniformly close to each other on a ball around a point $P$, fixed by one of these maps, generically generate a pseudo-group (up to a coordinate change centered at $P$)  with a non-trivial (with non-lower triangular linear part) vector field $X$ on the Lie pseudo-algebra of $G$. In this section our goal is to prove that if we are granted some generic conditions we can make that the Lie pseudo-algebra for the pseudo-groups generated by 2 H\'enon type maps contains ``several"  vector fields. 

\begin{defi}
Let $f:\B^n\hookrightarrow\C^n$ be a holomorphic map which is linearizable by a holomorphic change of coordinates $\Phi:\B^n\hookrightarrow\B^n$. If we let $G$ be the pseudo-group generated by $f$ and another map $g$ on the unit ball we say that:
\begin{enumerate}
    \item $\frak{G}$ has large affine part if $\Phi_*\frak{G}$ contains a copy of $\mathfrak{sl}(n, \mathbb{C}) \ltimes \mathbb{C}^n$.
    \item If $G$ fixes zero we will say $\frak{G}$ has large linear part if $\Phi_*\frak{G}$ contains a copy of $\mathfrak{sl}(n, \mathbb{C}) $.
\end{enumerate}
\end{defi}
In \cite[Theorem 5.1]{RebeloLoray} it was proved that for a pseudo-group $G$  with non-trivial Lie algebra (conatining some $X$ with non-lower triangular linear part) and if $G$ contains two maps: $f:\B^n\hookrightarrow \B^n$ linearizable at a fixed point with a contraction property and $g: \B^n_r\hookrightarrow \B^n$ close to the identity then up to checking a few more \textbf{generic conditions} we have that $\frak{G}$ has either large affine part or large linear part. For completeness, we present the this result:
\begin{theo}\cite[Theorem 5.1]{RebeloLoray}
   Let $G$ be a holomorphic pseudo-group on $\B^n$ whose Lie pseudo-algebra has a vector field $X\in\frak{G}(\B^n)$ with non-lower triangular linear part at the origin. Suppose $G$ contains a linear contraction $f:\B^n\hookrightarrow\B^n$ induced by a matrix $A$ and another map $g:\B^n_r\hookrightarrow\B^n$. Suppose further that $A$ and $B=D_0g$ fulfill the following conditions:
   \begin{enumerate}
       \item $A$ has eigenvalues $\lambda_1,\dots, \lambda_n$ pairwise distinct norm, none of them real and such that $0<\left|\lambda_n\right|^2<\left|\lambda_1\right|<\dots<\left|\lambda_n\right|<1$.
       \item For $i\neq j$ we have $\frac{\lambda_i}{\lambda_j}$ are pairwise distinct in norm, none of them real.
       \item Neither $B$ nor its inverse admit zero as entry.
   \end{enumerate}
   Then $\frak{G}(\B^n)$ has large linear part. If moreover, $g(\vec{0})\neq \vec{0}$ then $\frak{G}(\B^n)$ has large affine part. 
\end{theo}
 The  following result follows directly from this up to erasing some real subvarieties to the set $U_d$ in \cref{Theorem: AA}:
\begin{propo}\label{Propo: large affine/large linear part}
Let $P\in\C^2$, $0<\epsilon_1$, $h_1$ and $h_2$ be fixed and as in \cref{Theorem: AA}. Generically  the pseudo-algebra associated to the pseudo-group $G$ generated by $h_1$ and $h_2$ (up to conjugating by a translation) has either large affine part or large linear part.      
\end{propo}
\begin{proof}
Again, for simplicity assume $P$ is the origin and consider the set $U_d=U_d(h_1)$. Because of \cref{Lemma: Fixed point Henan map} the map $f=h_1^{-2}\circ h_2^2$ is a linearizable contraction centered at a point $Q$ near the origin. Notice also, that because of the Proposition we also have that the eigenvalues of $D_Qf$ have the property $0<\left|\hat{\lambda}_2\right|^2<\left|\hat{\lambda}_1\right|\leq\left|\hat{\lambda}_2\right|<1$ (because of the strong contraction property $(*)$). Consider also the map $g=h_1^{2}\circ h_2^{-2}$ which is a small perturbation of the identity in the unit ball. Because of \cref{Theorem: AA} we know that (generically) the pseudo-group $G$ generated by $h_1$ and $h_2$ on the unit ball induces a vector field $X\in\frak{G}(\B_r^2)$ with non-lower triangular linear part. Let $B=D_Qg$, then because of \cite[Theorem 5.1]{RebeloLoray} is enough to further erase the following real and complex subvarietes to our set $U_d(h_1)$:
\begin{itemize}
    \item[(1)] $\left\{\left|\hat{\lambda}_1\right|=\left|\hat{\lambda}_2\right|\right\}\cup\bigcup_{j=1,2}\left\{\lambda_i\in\R\right\}$.
    \item[(2)] $\left\{\lambda_1/\lambda_2\in\R\right\}.$

    \item[(3)]$\bigcup_{j=1,2}\left\{B^{\pm 1}\hat{v}_j\in \C\hat{v}_1\cup\C\hat{v}_2\right\}$ where $\hat{v}_1$, $\hat{v}_2$ generate the 2 eigen-spaces $E(\hat{\lambda}_1)$ and $E(\hat{\lambda}_2)$ respectively.
\end{itemize}
Notice that in the third item we are considering the eigenvalues to be distinct because the first item requires this. 
To see the resulting open set is non-empty we can do similarly as in \cref{Lemma: Roland}: set $0<\alpha<<1$, $0<\theta_1<\theta_2<<1$ small enough and solve the following equation for $b_1$ and $\tilde{\delta}$:
\begin{equation*}
    \lambda^2 - \frac{2\delta\tilde{\delta} + (a_1 - b_1)(b_1\delta - a_1\tilde{\delta})}{\delta^2}\lambda + \frac{\tilde{\delta}^2}{\delta^2}=(\lambda-(1-\alpha)e^{i\theta_1})\left(\lambda-\left(1-\alpha-\frac{\alpha^2}{2}\right)e^{i\theta_2}\right).
\end{equation*}
The resulting parameters will be near those of $h_1$ and in our open set. The proof is done. 
\end{proof}
We can now proof a version of \textbf{Theorem A} (appearing in \cref{SEC: Main results}) for some small ball:
\begin{theo}\label{Theorem: A}     
Let $h_1$ and $h_2$ be generalized H\'enon maps of degree $d$. Suppose that $h_1$ has a fixed
point $P \in \mathbb{C}^2$. Then there is an open set $V(h_1) \subset (\mathbb{C}\setminus\{0\})^2\times\C^d$ containing the parameters  of $h_1$ in its boundary and some $r > 0$ such that
if the parameters of $h_2$ satisfy $(\delta, a_d, a_{d-1},\dots ,a_0)\in V(h_1)$ then the group $\Gamma = \langle h_1,h_2 \rangle$ ``acts minimally on $\mathbb{B}^2_r(P) $ minus one point'', that is for some $\tilde{P}\in \mathbb{B}^2_r(P)$ we have:
\begin{align}
\mbox{For any $Q \in \mathbb{B}^2_r(P) \setminus\{\tilde{P}\}$ we have $\overline{\Gamma \cdot Q} \supset \mathbb{B}^2_r(P) $.}
\end{align}
Here, $\Gamma \cdot Q$ denotes the orbit of $Q$ under all elements of $\Gamma$.
 \end{theo}
\begin{rem}\label{Rem: Julio}
    In the proof of \textbf{Theorem A} we will show the existence of a map $h_3\in\langle h_1,h_2\rangle$ with $\tilde{P}\in \C^2$ (near $P$) an attracting fixed point. It turns we can replace the ball $\B^2_r(P)$ in \textbf{Theorem A} for the basin of attraction $W^s(\tilde{P})$ for $\tilde{P}$ under $h_3.$
\end{rem}

\begin{proof}[Proof of \cref{Theorem: A}]
Without losing generality let $P=(0,0)$ and $h_1(x,y)=(y,a_dy^d+\dots +a_1y-\delta x)$ and consider the coefficient space $((b_j),\tilde{\delta})_{0\leq j\leq d}$. Clearly, there is some $\tilde{\epsilon}>0$ (possibly smaller than $\epsilon_1$) such that if $\left|a_j-b_j\right|,\left|\delta-\tilde{\delta}\right|,\left|b_0\right|<\tilde{\epsilon}$ and if $\tilde{h}_2(x,y)=(y,b_dy^d+\dots +b_1y-\tilde{\delta} x)$ has coefficients in $U_d(h_1)$ implies that the map $h_2(x,y)=\tilde{h}_2(x,y)+(0,b_0)$ together with $h_1$ satisfy the hypothesis of \cref{Theorem: AA}. Then we can define:
\begin{equation}\label{EQ: V_d}
   V_d= \left\{((b_j),\tilde{\delta})_{0\leq j\leq d}:\left|a_j-b_j\right|,\left|\delta-\tilde{\delta}\right|,\left|b_0\right|<\tilde{\epsilon}\,\,\, \mbox{and } \mbox{coeff}(\tilde{h}_2)\in U_d\right\}.
\end{equation}
By construction for any map $h_2(x,y)=(y, b_dy^d+\dots+b_0-\tilde{\delta}x)$ with coefficients in $V_d$ we have that $f=h_1^{-2}\circ h_2^2$ has strong contraction property $(*)$ at some fixed point $\tilde{P}$ very close to the origin. Up to reducing $\tilde{\epsilon}$, the proximity of $\tilde{P}$ with the origin makes $f$ and $g$ being small perturbations of the identity and the contraction $f_0(z)=\lambda_0z$ on a ball with radius  $1/2<r\leq 1$, and thus up to homothety we have that because of \cref{Propo: large affine/large linear part} the pseudo-group generated by $f$ and $g$ (notice we have more maps to apply but these are enough) has Lie pseudo-algebra with $\frak{G}(\B^2_r(\tilde{P}))$ having large linear part or large affine part (depending on whether or not $g$ fixes $\tilde{P}$). In any case, as $\mathfrak{sl}(n, \mathbb{C}) $ acts transitively on $\B^2\setminus\{0\}$ and $\mathfrak{sl}(n, \mathbb{C}) \ltimes \mathbb{C}^n$ acts transitively on $\B^2$, then we have the minimality (at the very least in a small ball centered at $P=(0,0)$ minus the $\tilde{P}$). Notice that any conjugation by translation, homothety or by a linearization that we did can be undone bringing back the minimality to our original coordinates, let $V(h_1)$ be the set $V_d(h_1)$ after the deleting of these subvarieties and change of coordinates. The proof is done. 
\end{proof}
\begin{rem}
    Notice that this estimate $1/2<r\leq 1$ is a crude estimate because up to picking $h_2$ closer to $h_1$ so that the point $\tilde{P}$ is closer to the origin, we can increase this radius. Also, recall that in \cref{Rem: Julio} we said that we can replace this ball by the basin of attraction of the attracting fixed point (see for example \cite[Property 6.0]{RebeloLoray}.)
\end{rem}
\begin{eg}
Consider the H\'enon map $h_1(x,y)=(y,y^2+2y-x)$ and its perturbation 
\begin{equation*}
     h_2(x,y)=(y, y^2 + (1.999999999374 + 0.00000008i)y - 0.989975x + 
  0.000000000125).
\end{equation*} Using Mathematica at $50$-digit working precision, we find a fixed point $Q = (x_0, y_0)$ of the map $f=h_1^{-2}\circ h_2^2$ near the origin given by
\[
x_0 \approx 1.24688 \times 10^{-8} + 9.95019 \times 10^{-14} i, \qquad 
y_0 \approx -1.24688 \times 10^{-8} + 2.96511 \times 10^{-13} i.
\]
The differential $D_Q f$ at this point is
\[
A=D_Q f \approx 
\begin{pmatrix}
0.989975 + 1.58396 \times 10^{-7} i & -0.02005 - 4.03224 \times 10^{-7} i \\
-6.19724 \times 10^{-10} + 7.9198 \times 10^{-8} i & 0.989975 - 1.6 \times 10^{-7} i
\end{pmatrix},
\]
whose eigenvalues are strictly complex numbers with norms $|\lambda_1| \approx 0.989947$,  $|\lambda_2| \approx 0.990003$. So, $f$ checks the contraction condition and it's linearizable near $Q$, it also fulfills the first 2 generic conditions required. On the other hand, the map $g=h_1^2\circ h_2^{-2}$ has matrix $D_Qg$:

\begin{equation*}
    B=D_Q g \approx\begin{pmatrix}
0.96921 - 1.41581 \times 10^{-7} i & 0.0204581 + 7.32786 \times 10^{-8} i \\
-0.0818325 - 3.37896 \times 10^{-7} i & 1.05104 + 1.40216 \times 10^{-7} i
\end{pmatrix}.
\end{equation*}
 With this it can be also checked numerically that $B^{\pm 1}\hat{v}_j\notin \C\hat{v}_1\cup\C\hat{v}_2$, so the group $\langle h_1,h_2\rangle$ acts minimally on some neighborhood of $Q$.    
\end{eg}

\section{Extension of minimality and Proof of Theorem A}\label{sec; estension of minimality}
In \cite[Section 6]{RebeloLoray} the authors emphasize that the local minimality can be extended to a larger domain. In particular, in our case this implies the local density on $\B^2_r(P)$ for the large affine part case (or on the punctured ball $\B^2_r(P)^*:=\B^2_r(P)\setminus\{P\}$ for the large linear part case) granted by \cref{Theorem: A} extends to minimality on $\bigcup_{\langle h_1,h_2\rangle}f(\B^2(P)^*)$. In this section we prove this well-known lemma for the sake of completeness and discuss their implications for the case that we are studying, in particular for groups containing a hyperbolic H\'enon map.
\begin{lemma}\label{Lemma: extending dense orbits}
    Let $G$ be a pseudo-group generated by maps $f_1, \dots f_k$ on the unit ball $\B^n$ with large affine part or large linear part on some ball $\B^n_r$. Then the minimality extends to $$M=\bigcup_{f\in G}f(\B^n(P)^*).$$ 
\end{lemma}
\begin{proof}
    Given $Q_1, Q_2\in M$ and $\epsilon>0$ small. We claim  there is an element of the orbit of $Q_1$ $\epsilon$-close to $Q_2$. By hypothesis we have local density on $\B^n_r(P)\setminus\{P\}$ either in the large affine part case or in the large linear part case. By definition of $M$ there exist some maps $g_1, g_2\in \langle f_1,\dots, f_k\rangle$ such that $g_1(Q_1), g_2(Q_2)\in \B^n_r(P)^*$. As these maps are local biholomorphisms, notice that there is some $\delta>0$ such that if $\|g_2(Q_2)-P'\|<\delta$ then $\|Q_2-g_2^{-1}(P')\|<\epsilon$. Then, let $w\in G$ be such that $w(g_1(Q_1))$ is $\delta/2$-close to $g_2(Q_2)$ (as $G\cdot g_1(Q_1)$ dense in $\B^n_r(P)^*$). Thus, we have $\|Q_2-g_2^{-1}(w(g_1(Q_1)))\|<\epsilon$. The proof is done.
\end{proof}
\begin{rem}
As classical H\'enon maps $f(x,y)=(y,y^2+c-\delta x)$  and also generalized H\'enon maps have constant Jacobian determinant, then we can create examples of groups generated by H\'enon maps acting minimally on unbounded sets. For example, if $f:\C^2\to \C^2$ is a hyperbolic generalized H\'enon map with an attracting or repelling fixed point $P\in\C^2$. Then there exists a connected open set $W\ni P$ subset of $K^+_f$ or $K_f^-$ respectively with infinite volume. Indeed, as $f$ and $f^{-1}$ have constant Jacobian determinant then, suppose that $P$ is attracting and set $W:=W^s(P)=\bigcup _{n}f^{-n}\left(\B^2_{r_0}(P)\right)\subset K_f^+$ then,  \begin{equation*}
      \mbox{Vol}(f^{-n}\left(\B^2_{r_0}(P)\right))\underset{n\to \infty}{\to}\infty.
  \end{equation*}
\end{rem}

In reality we can extend these properties to every point on the interior of $K^+_f$. For that we need an auxiliary result which can be understood as a slightly stronger version of \cref{Lemma: Fixed point Henan map}
\begin{propo}\label{Propo: Big ball of attraction}
Let $f:\C^2\to\C^2$ be a generalized H\'enon map fixing a point $P$. For any $R\geq 1$, then there is a non-empty open set $V_R(f)\subset U(f)$ (where $U(f)$ is the open set prescribed in \textbf{Theorem A}) such that if $g$ is generalized H\'enon map of degree $d$ with parameters in $V_R(f)$ then $h=f^{-2}\circ g^2$ has an attracting fixed point $Q$ close to $P$ and $\B^2_{R/3}(P)\subset W^s(Q)$. Moreover, $h$ is linearizable at the ball $\B^2_{R/2}(Q)$.     
\end{propo}
\begin{proof}
Without lose of generality assume $P$ is the origin. Let's use the notation $f(x,y)=(y, P(y)-\delta x)$ and $g(x,y)=(y,Q(y)-\tilde{\delta}x)$ for $g$ with parameters in $U_d(f)$ (where this set was defined in the proof of \cref{Propo: A}). Set $$M=\max\left\{\displaystyle \sup_{\mbox{coeff}(g)\in U_d(H), (x,y)\in \B^2_R}\left|Q(y)-\tilde{\delta} x\right|,R\right\}.$$
Notice that $M<\infty$ as $\B^2_R$ is bounded and the maps with coefficients in $U_d(f)$ are perturbations of $f$. As $f^{-1}$ is uniformly continuous on the poly-disc $\overline{\D_R\times\D_M}$, then given $\epsilon>0$ there is some $\frac{\epsilon}{3}>\delta_0>0$ such that for any $(a,b)\in \D_R\times \D_M$, any $0<\left|\lambda-1\right|<\delta_0$ and any $\left|w\right|<\delta_0$  we have:
\begin{equation*}
    \|f^{-1}(w+\lambda a, b)-f^{-1}(\lambda a,b)\|<\epsilon.
\end{equation*}
Fix some $0<\left|\lambda_0\right|<1$ satisfying $\left|\lambda_0-1\right|<\frac{1}{2}\min\{\epsilon_2,\delta_0(\epsilon)\}$ where $\epsilon_2>0$ is as in \cref{Prop. 2.0 RL}. As $d$ is fixed, further require that for every $j=1,\dots, d$ we have: $$\left|\lambda_0^j-1\right|<\frac{1}{2}\min\{\epsilon_2,\delta_0(\epsilon)\}.$$
\textbf{Claim:}  Up to controlling the distance of parameters $(\tilde{\delta}, b_d,\dots, b_1,b_0)\in U_d(f)$ to parameters $(\delta,a_d,\dots,a_1,0)$ the map $h=f^{-2}\circ g^2$ is an $\epsilon_{\lambda_0}/2$-perturbation of the map $f_0(\mathbf{z}):=\lambda_0\mathbf{z}$ on $\B^2_{R}$. Indeed, require the following conditions for the parameters of $g$:

\begin{itemize}
\item[(i)]$\left|\tilde{\delta}^j-\delta^j \lambda_0^j\right|<\frac{1}{2}\min\{\epsilon_{\lambda_0},\delta_0(\epsilon)\}$
    \item[(ii)] $\left|a_j-b_j\right|<\min\{\delta_0, \frac{\delta\delta_0}{2}\frac{M-1}{M^{d+1}-1}\}$
    \item[(iii)] $\left|b_0\right|<\min\{\epsilon,\frac{\delta\delta_0}{2}\}.$
\end{itemize}
First, notice that if $\left|w\right|<M$ we have by our conditions on the coefficients that:
  \begin{equation}\label{Eq: Maximum drift M norm}
      \left|Q(w)-P(w)\right|\leq \left|b_0\right|+\displaystyle\sum_{j=0}^{d-1}\left|b_{d-j}-a_{d-j}\right|M^{d-j}<\delta\delta_0.
  \end{equation}
It follows from this that for $(x,y)\in \B^2_R$ we can write:
  
  $$f^{-1}\circ g^2(x,y)=\left(w+\frac{\tilde{\delta}}{\delta}y, Q(y)-\tilde{\delta} x\right)\,\,\mbox{where}\,\,\left|w\right|<\delta_0.$$
  Then, by our considerations from above we have that for any $(x,y)\in \B^2_R$:
  \begin{equation}
      \left\lVert f^{-2}\circ g^2(x,y)-f^{-1}\left(\frac{\tilde{\delta}}{\delta}y,Q(y)-\tilde{\delta} x\right)\right\rVert<\epsilon.
  \end{equation}
  But, 
  \begin{equation*}
      f^{-1}\left(\frac{\tilde{\delta}}{\delta}y,Q(y)-\tilde{\delta} x\right)=\left(\frac{\tilde{\delta}}{\delta}x+\frac{P\left(\frac{\tilde{\delta}}{\delta}y\right)-Q(y)}{\delta},\frac{\tilde{\delta}}{\delta}y\right). \end{equation*}

But for $(x,y)\in \B^2_R$ this polynomial is such that:      
  $$\left| \frac{P\left(\frac{\tilde{\delta}}{\delta}y\right)-Q(y)}{\delta}\right|<\epsilon+2\left(\displaystyle\sum_{j=1}^d\left|a_j\right|\frac{\epsilon}{3\delta}\right)+\frac{\epsilon}{3\delta}$$
As the parameters, $(\delta, (a_j))$ are fixed then this proves we can make $h=f^{-2}\circ g^2$ an $\epsilon_{\lambda_0}$-perturbation of $f_0(\mathbf{z})=\lambda_0z$ up to starting with a sufficiently small $\epsilon.$ Then again, for the proximity of the parameters we have that this map is also a contraction on $\B^2_R$ and has a fixed point $Q$ near the origin. To show $f$ is linearizable note that because of the Cauchy estimates any directional derivative of $h$ is such that: 
    \begin{equation}
\left|\|D_vh(Q)\|-\left|\lambda_0\right|\right|\leq\left|D_vh(Q)-\lambda_0v\right|\leq 2\left(\displaystyle\sup_{\|z-Q\|=\frac{R}{2}}\left|h(\mathbf{z})-\lambda_0 \mathbf{z}\right|\right)\leq 2\epsilon_{\lambda_0}.
    \end{equation}
    
    and the rest is the same as in \cref{Lemma: Fixed point Henan map}.
    \end{proof}
We recall the summary of the description of the dynamics of a single H\'enon map  $h$ as described by \cite{bedford-henon}:

\vspace{0.3 cm}

\begin{center}
\tikzset{every picture/.style={line width=0.75pt}} 

\begin{tikzpicture}[x=0.75pt,y=0.75pt,yscale=-1,xscale=1]

\draw  (177,204.03) -- (449,204.03)(204.2,26.73) -- (204.2,223.73) (442,199.03) -- (449,204.03) -- (442,209.03) (199.2,33.73) -- (204.2,26.73) -- (209.2,33.73)  ;
\draw   (204.2,112.73) -- (318,112.73) -- (318,204.03) -- (204.2,204.03) -- cycle ;
\draw    (318,112.73) -- (420,22.73) ;
\draw  [dash pattern={on 0.84pt off 2.51pt}]  (368,149) .. controls (404.45,184.2) and (435.07,162.41) .. (429.29,123.52) ;
\draw [shift={(429,121.73)}, rotate = 80.07] [color={rgb, 255:red, 0; green, 0; blue, 0 }  ][line width=0.75]    (10.93,-3.29) .. controls (6.95,-1.4) and (3.31,-0.3) .. (0,0) .. controls (3.31,0.3) and (6.95,1.4) .. (10.93,3.29)   ;
\draw    (279,191.73) .. controls (301.77,167.97) and (290.24,132.45) .. (249.25,169.59) ;
\draw [shift={(248,170.73)}, rotate = 317.12] [color={rgb, 255:red, 0; green, 0; blue, 0 }  ][line width=0.75]    (10.93,-3.29) .. controls (6.95,-1.4) and (3.31,-0.3) .. (0,0) .. controls (3.31,0.3) and (6.95,1.4) .. (10.93,3.29)   ;
\draw    (238,156.73) -- (238,87.73) ;
\draw [shift={(238,85.73)}, rotate = 90] [color={rgb, 255:red, 0; green, 0; blue, 0 }  ][line width=0.75]    (10.93,-3.29) .. controls (6.95,-1.4) and (3.31,-0.3) .. (0,0) .. controls (3.31,0.3) and (6.95,1.4) .. (10.93,3.29)   ;
\draw    (354,165.73) -- (303,164.77) ;
\draw [shift={(301,164.73)}, rotate = 1.08] [color={rgb, 255:red, 0; green, 0; blue, 0 }  ][line width=0.75]    (10.93,-3.29) .. controls (6.95,-1.4) and (3.31,-0.3) .. (0,0) .. controls (3.31,0.3) and (6.95,1.4) .. (10.93,3.29)   ;
\draw    (373,103.73) -- (322.54,62.01) ;
\draw [shift={(321,60.73)}, rotate = 39.59] [color={rgb, 255:red, 0; green, 0; blue, 0 }  ][line width=0.75]    (10.93,-3.29) .. controls (6.95,-1.4) and (3.31,-0.3) .. (0,0) .. controls (3.31,0.3) and (6.95,1.4) .. (10.93,3.29)   ;
\draw    (289,97.73) -- (289,17.73) ;
\draw [shift={(289,15.73)}, rotate = 90] [color={rgb, 255:red, 0; green, 0; blue, 0 }  ][line width=0.75]    (10.93,-3.29) .. controls (6.95,-1.4) and (3.31,-0.3) .. (0,0) .. controls (3.31,0.3) and (6.95,1.4) .. (10.93,3.29)   ;

\draw (176,18.4) node [anchor=north west][inner sep=0.75pt]    {$|y|$};
\draw (455,199.4) node [anchor=north west][inner sep=0.75pt]    {$|x|$};
\draw (311,209.4) node [anchor=north west][inner sep=0.75pt]    {$R$};
\draw (261,11.4) node [anchor=north west][inner sep=0.75pt]    {$\infty $};
\draw (231,43.4) node [anchor=north west][inner sep=0.75pt]    {$V^{-}$};
\draw (403,96.4) node [anchor=north west][inner sep=0.75pt]    {$V^{+}$};
\draw (396,4.4) node [anchor=north west][inner sep=0.75pt]    {$|y|=|x|$};
\draw (218,158.4) node [anchor=north west][inner sep=0.75pt]    {$V$};
\draw (183,105.4) node [anchor=north west][inner sep=0.75pt]    {$R$};

\end{tikzpicture}
\end{center}
Where:
\begin{enumerate}
    \item $h(V\cup V^-)\subset  V\cup V^-;$
    \item $h(V^-)\subset V^-;$
    \item For all $(x,y)\in V^-$  we have $\displaystyle \lim_{n \to \infty}\left\| h^{n}(x,y)\right\|=\infty $ and
    \item The dashed arrow represents that the forward orbit of a point $(x,y)\in V^+$ under $h$ can only remain in $V^+$ a finite amount of time and after that this orbit has to go either to $V$ or enter the $V^-$ region and escape to infinity.
\end{enumerate}

\begin{proof}[Proof of Theorem A]
Because of \cref{Propo: Big ball of attraction} we can pick the parameter set $U(h_1)$ to be such that any generalized H\'enon map $h_2$ with coefficients on $U(h_1)$ is such that $f=h_1^{-2}\circ h_2^2$ has an attracting fixed point $\tilde{P}$ with basin of attraction containing an open  ball $\B^2_L(\tilde{P})$ with radius $L$ large enough so this ball contains the whole set $V$ of the filtration of $h_1$ (in the figure above) and its boundary on its interior. As the H\'enon maps with parameters in $U(h_1)$ are small perturbations of $h_1$, after a slight increase in the filtration parameter $R$ if needed, we may assume without loss of generality that every $h_2$ with coefficients in $U(h_1)$ shares the same filtration with $h_1$. Let $(x,y)\in K^+(h_1)\setminus\{\tilde{P}\}$, we want to show that $(x,y)$ has dense orbit in the maximal domain $\Omega$ where the group acts minimally. If $(x,y)\in \B^2_L(\tilde{P})$ this is clear, so suppose $(x,y)\notin \B^2_L(\tilde{P})$, then $(x,y)\notin V$. Then either $(x,y)\in V^+$ or $(x,y)\in V^-$ but the second option is not possible as the orbit of a point in $V^-$ diverges to $\infty$ under forward iteration of $h_1$. So, $(x,y)\in V^+$, and we know that a point in $V^+$ has to eventually go to $V$ or $V^-$ under iteration of $h_1$, again this implies that for some $n\in\N$ large enough we have $h_1^n(x,y)\in V\subset \B^2_L(\tilde{P})$ (as the forward orbit of $(x,y)$ under $h_1$ remains bounded), this means (if $(x,y)$ is generic in the sense of not being a common fixed point of $h_1$ and $h_2$) that the orbit of $h^n(x,y)$ under $\langle h_1, h_2\rangle$ is dense in $\Omega$. Notice that by continuity as $h_1^n(x,y)\in V$ a small ball around $(x,y)$ is send to $V$ under $h_1^n$ and hence all these points have minimal dynamics in $\Omega$. The proof is analogous for generic points in $K^+(h_2)$, $K^-(h_1)$ and $K^-(h_2)$. The result follows once we remove from $U(h_1)$ the subvarieties that yield periodic points common to $h_1$ and $h_2$.
\end{proof}
\section{Proofs of Theorem B and C}\label{SEC: Proofs of old results}
We consider the holomorphic and random dynamics of the so called family of 'Ping-pong' examples of groups generated by H\'enon type maps, more precisely: let $h_j(x,y)=\left(y,P_j(y)-\delta_j x\right)$ for $j=1,2$ be two generalized H\'enon maps and consider the group:  \begin{equation}\label{Eq: G}
  \Gamma'=\langle h_1,\tilde{h}_2\rangle\,\,\, \mbox{where}\, \,\, \tilde{h}_2:=R_{\theta}^{-1}\circ h_2\circ R_{\theta}. 
 \end{equation}
 Here, $R_{\theta}:\C^2\to\C^2$ is the linear transformation induced by the matrix $\begin{pmatrix}
\cos\theta & -\sin\theta \\
\sin\theta & \cos\theta
\end{pmatrix}$ with $\theta\in(0,2\pi)\setminus\{\frac{\pi}{2},\frac{3\pi}{2},\pi\}$. Notice that because of the choice of the rotation we have  that $\#\{I_{h_1},I_{\tilde{h}_2}, I_{h_1^{-1}},I_{\tilde{h}^{-1}_2}\}=4$ (as birational maps of $\CP^2$). That implies by the Ping-pong lemma that $\Gamma'\cong \F_2$ as we have 4 neighborhoods of these indeterminate points that jump between each other depending on which map we apply (see \cite[Lemma 3]{Quintero-Santander2026}.) \textbf{Theorem B} is about the Fatou set that we define as follows: 
\begin{defi}
    The Fatou set $\mathcal{F}(\Gamma')$ is the largest open subset of $\C^2$ such that the group $\Gamma'$ forms a normal family. The Julia set $\mathcal{J}(\Gamma')$ of $\Gamma'$ is defined as the complement of the Fatou set.
\end{defi}

\begin{proof}[Proof of Theorem B] \textbf{First half:} Let $\mathcal{L}_\infty$ denote the line at infinity in $\CP^2$. Notice that $h_1\left(\mathcal{L}_\infty\setminus\{[1:0:0]\}\right)=[0:1:0]$ because of this there is an open truncated cone around this superattracting fixed point, moreover, as $[0:1:0]\notin \{I_{h_1},I_{\tilde{h}_2},I_{\tilde{h}^{-1}_2}\}$ then we can assume that every point in this cone $W_3$ increases more than twice its norm under the 3 maps $\{h_1, \tilde{h}_2, \tilde{h}^{-1}_2\}$. In an analogous way, there are truncated cones $W_2, W_1$ and $W_4$ such that points in there increase in norm under application of $\{\tilde{h}_2^{-1}, h_1,h_1^{-1}\}$, $\{ \tilde{h}_2, h_1, h_1^{-1}\}$ and $\{h_1^{-1}, \tilde{h}_2,\tilde{h}_2^{-1}\}$ respectively as in the following figure: 
\vspace{0.2 cm}

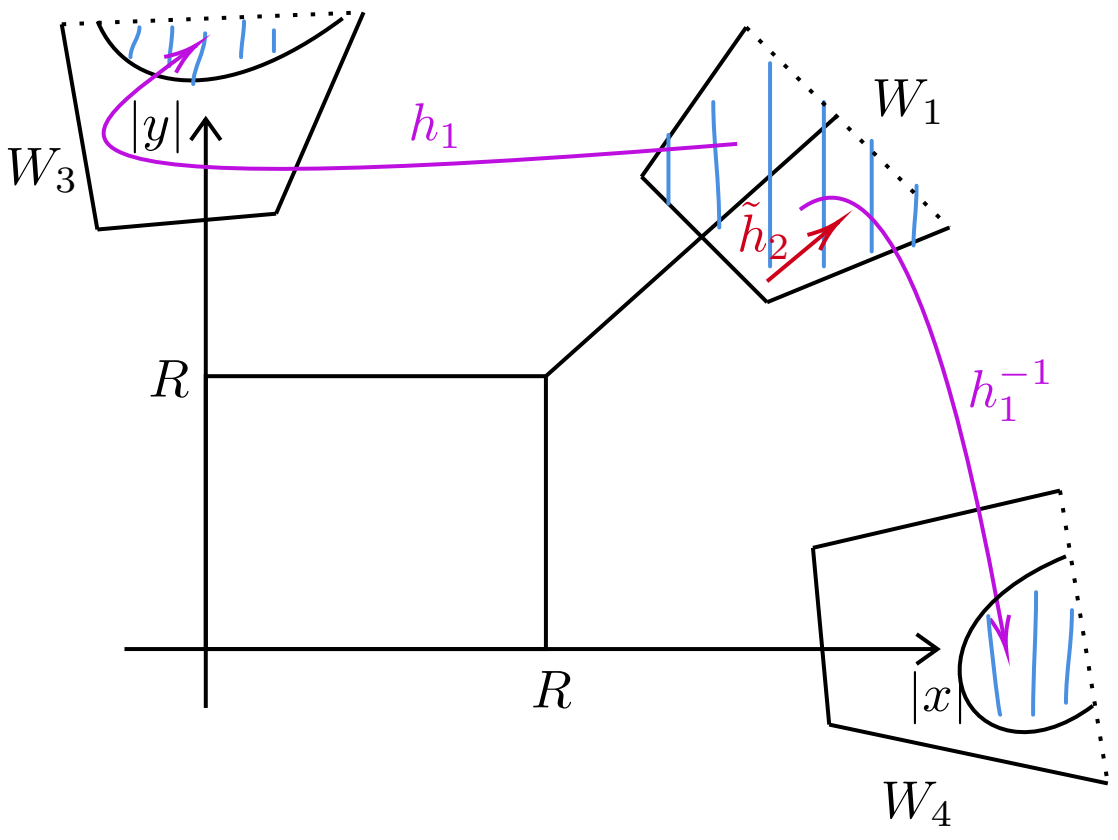
\begin{center}

\tikzset{every picture/.style={line width=0.75pt}} 

\begin{tikzpicture}[x=0.75pt,y=0.75pt,yscale=-0.75,xscale=0.75]

\draw  (138,236.03) -- (410,236.03)(165.2,58.73) -- (165.2,255.73) (403,231.03) -- (410,236.03) -- (403,241.03) (160.2,65.73) -- (165.2,58.73) -- (170.2,65.73)  ;
\draw   (165.2,144.73) -- (279,144.73) -- (279,236.03) -- (165.2,236.03) -- cycle ;
\draw    (279,144.73) -- (376,58) ;
\draw    (311,78) -- (353,120) ;
\draw    (311,78) -- (346,28) ;
\draw    (353,120) -- (414,95) ;
\draw    (368.34,202.16) -- (373.79,261.3) ;
\draw    (368.34,202.16) -- (451,183) ;
\draw    (373.79,261.3) -- (467,281) ;
\draw    (128.93,95.66) -- (188.72,90.36) ;
\draw    (128.93,95.66) -- (117,27) ;
\draw    (188.72,90.36) -- (218,23) ;
\draw  [color={rgb, 255:red, 74; green, 144; blue, 226 }  ,draw opacity=1 ][line width=0.75] [line join = round][line cap = round] (335,53) .. controls (335,67.12) and (337,78.7) .. (337,95) ;
\draw  [color={rgb, 255:red, 74; green, 144; blue, 226 }  ,draw opacity=1 ][line width=0.75] [line join = round][line cap = round] (354,40) .. controls (354,62.67) and (354,85.33) .. (354,108) ;
\draw  [color={rgb, 255:red, 74; green, 144; blue, 226 }  ,draw opacity=1 ][line width=0.75] [line join = round][line cap = round] (372,53) .. controls (372,71.33) and (372,89.67) .. (372,108) ;
\draw  [color={rgb, 255:red, 74; green, 144; blue, 226 }  ,draw opacity=1 ][line width=0.75] [line join = round][line cap = round] (388,66) .. controls (388,78.33) and (388,90.67) .. (388,103) ;
\draw  [color={rgb, 255:red, 74; green, 144; blue, 226 }  ,draw opacity=1 ][line width=0.75] [line join = round][line cap = round] (403,81) .. controls (403,90.13) and (402,93.6) .. (402,101) ;
\draw  [color={rgb, 255:red, 74; green, 144; blue, 226 }  ,draw opacity=1 ][line width=0.75] [line join = round][line cap = round] (320,64) .. controls (320,71.67) and (320,79.33) .. (320,87) ;
\draw [color={rgb, 255:red, 189; green, 16; blue, 224 }  ,draw opacity=1 ]   (364,89) .. controls (403.2,59.6) and (426.07,201.15) .. (432.62,234.12) ;
\draw [shift={(433,236)}, rotate = 258.31] [color={rgb, 255:red, 189; green, 16; blue, 224 }  ,draw opacity=1 ][line width=0.75]    (10.93,-3.29) .. controls (6.95,-1.4) and (3.31,-0.3) .. (0,0) .. controls (3.31,0.3) and (6.95,1.4) .. (10.93,3.29)   ;
\draw    (453,205) .. controls (390,231) and (422,285) .. (462,255) ;
\draw  [dash pattern={on 0.84pt off 2.51pt}]  (451,183) -- (467,281) ;
\draw  [color={rgb, 255:red, 74; green, 144; blue, 226 }  ,draw opacity=1 ][line width=0.75] [line join = round][line cap = round] (427,225) .. controls (427,226.31) and (430.39,257.39) .. (431,258) ;
\draw  [color={rgb, 255:red, 74; green, 144; blue, 226 }  ,draw opacity=1 ][line width=0.75] [line join = round][line cap = round] (443,217) .. controls (443,231.85) and (442,242.88) .. (442,258) ;
\draw  [color={rgb, 255:red, 74; green, 144; blue, 226 }  ,draw opacity=1 ][line width=0.75] [line join = round][line cap = round] (455,223) .. controls (455,234.59) and (453,243.16) .. (453,254) ;
\draw    (129,26) .. controls (139,50) and (171,55) .. (211,25) ;
\draw  [dash pattern={on 0.84pt off 2.51pt}]  (117,27) -- (159.05,25.33) -- (218,23) ;
\draw  [dash pattern={on 0.84pt off 2.51pt}]  (346,28) -- (414,95) ;
\draw  [color={rgb, 255:red, 74; green, 144; blue, 226 }  ,draw opacity=1 ][line width=0.75] [line join = round][line cap = round] (143,28) .. controls (143,31.51) and (140,34.13) .. (140,38) ;
\draw  [color={rgb, 255:red, 74; green, 144; blue, 226 }  ,draw opacity=1 ][line width=0.75] [line join = round][line cap = round] (154,28) .. controls (154,32.95) and (153,35.62) .. (153,41) ;
\draw  [color={rgb, 255:red, 74; green, 144; blue, 226 }  ,draw opacity=1 ][line width=0.75] [line join = round][line cap = round] (165,30) .. controls (165,36.54) and (161,41.33) .. (161,47) ;
\draw  [color={rgb, 255:red, 74; green, 144; blue, 226 }  ,draw opacity=1 ][line width=0.75] [line join = round][line cap = round] (178,26) .. controls (178,30.01) and (177,33.99) .. (177,38) ;
\draw  [color={rgb, 255:red, 74; green, 144; blue, 226 }  ,draw opacity=1 ][line width=0.75] [line join = round][line cap = round] (188,29) .. controls (188,31.33) and (188,33.67) .. (188,36) ;
\draw [color={rgb, 255:red, 189; green, 16; blue, 224 }  ,draw opacity=1 ]   (343,67) .. controls (77.68,88.78) and (121.09,64.5) .. (160.8,34.9) ;
\draw [shift={(162,34)}, rotate = 143.13] [color={rgb, 255:red, 189; green, 16; blue, 224 }  ,draw opacity=1 ][line width=0.75]    (10.93,-3.29) .. controls (6.95,-1.4) and (3.31,-0.3) .. (0,0) .. controls (3.31,0.3) and (6.95,1.4) .. (10.93,3.29)   ;
\draw [color={rgb, 255:red, 208; green, 2; blue, 27 }  ,draw opacity=1 ]   (353,113) -- (375.46,94.28) ;
\draw [shift={(377,93)}, rotate = 140.19] [color={rgb, 255:red, 208; green, 2; blue, 27 }  ,draw opacity=1 ][line width=0.75]    (10.93,-3.29) .. controls (6.95,-1.4) and (3.31,-0.3) .. (0,0) .. controls (3.31,0.3) and (6.95,1.4) .. (10.93,3.29)   ;

\draw (137,50.4) node [anchor=north west][inner sep=0.75pt]    {$|y|$};
\draw (398,241.4) node [anchor=north west][inner sep=0.75pt]    {$|x|$};
\draw (272,241.4) node [anchor=north west][inner sep=0.75pt]    {$R$};
\draw (144,137.4) node [anchor=north west][inner sep=0.75pt]    {$R$};
\draw (386,43.4) node [anchor=north west][inner sep=0.75pt]    {$W_{1}$};
\draw (418,137.4) node [anchor=north west][inner sep=0.75pt]  [color={rgb, 255:red, 189; green, 16; blue, 224 }  ,opacity=1 ]  {$h_{1}^{-1}$};
\draw (231,51.4) node [anchor=north west][inner sep=0.75pt]  [color={rgb, 255:red, 189; green, 16; blue, 224 }  ,opacity=1 ]  {$h_{1}$};
\draw (341,84.4) node [anchor=north west][inner sep=0.75pt]  [color={rgb, 255:red, 208; green, 2; blue, 27 }  ,opacity=1 ]  {$\tilde{h}_{2}$};
\draw (389,278.4) node [anchor=north west][inner sep=0.75pt]    {$W_{4}$};
\draw (96,66.4) node [anchor=north west][inner sep=0.75pt]    {$W_{3}$};

\end{tikzpicture}
\end{center}

Without losing generality, due to the escaping behavior of H\'enon maps we can consider these sets to be periodic in the following sense: if $\{a,b,b^{-1}\}$ are the three maps that double the norm for points in $W_i$ (where $a$ gives the main attracting direction) then $b(W_i)\subset W_j$ where $W_j$ increases length under $\{b,a, a^{-1}\}$, analogously for $b^{-1}$. Such truncated cones are as in the illustration above. 
In particular, if $(x,y)\in W_1$ and $\omega_1\in\{\tilde{h}_2,h_1,h_1^{-1}\}$ and there are no trivial reductions in the composition $S_n(\omega)=\omega_n\circ\dots\circ \omega_2\circ \omega_1$ we have:
\begin{equation}\label{Eq: increasing W1}
    \|S_n(\omega)\cdot (x,y)\|>2^n\|(x,y)\|.
\end{equation}
Analogous results follow for each $W_j$. Using the continuity of $h_1$ far from $p=[1:0:0]$ we can obtain by exhaustion an open set $V_1$ containing $\mathcal{L}_\infty\setminus\{p\}$ such that $h_1(V_1)\subset W_3$, where $W_3$ is the truncated cone around $q=[0:1:0]$. Analogously, there are neighborhoods $V_2$, $V_3$ and $V_4$ of $\mathcal{L}_\infty\setminus\{q\}$, $\mathcal{L}_\infty\setminus\{\tilde{p}\}$, $\mathcal{L}_\infty\setminus\{\tilde{q}\}$  respectively (Where $\tilde{p}$ and $\tilde{q}$ are the indeterminations of $\tilde{h}_2$ and $\tilde{h}^{-1}_2$) with analogous properties. Set $U=\bigcap _{i=1}^4V_i$ which is clearly open and non-empty. Moreover, notice that $U$ was designed so that the orbit of $(x,y)\in U\cap \C^2$ goes towards infinity under any walk $S_n(\omega)=\omega_{n}\circ\dots\circ\omega_1$ such that the length of the finite word $S_n(\omega)$ goes to infinity as $n\to\infty$. This because if  $\mbox{length}(S_n(\omega))=k$ by construction we have

\begin{equation}\label{Eq: increasing U}
    \|S_n(\omega)\cdot(x,y)\|>2^{k-1}\|(x,y)\|.
\end{equation}

Clearly, there are sequences $\omega\in (\Gamma')^\N$ with $\mbox{length}(S_n(\omega))\not\to \infty$ as $n\to\infty$. However, those types of sequences are such that $(S_n(\omega))_{n\in\N}$ has a convergent subsequence (in fact a constant subsequence) by the pigeonhole principle  as we are limited by the bound over the length of $S_n(\omega)$ and we work over a finite alphabet. As normality includes also the case when the sequence of maps diverges locally to infinity, then there is always a locally uniformly convergent subsequence for any $\omega\in (\Gamma')^\N$ and any point in $U$, meaning $U\subset\mathcal{F}(\Gamma')$.
\vspace{0.15 cm}

\textbf{Second half:} 
 As $\theta>0$ (but small) then the 4 indeterminations do not overlap and because of the first half we still have clearly a non-empty Fatou set for $\Gamma'$. Pick $0<\theta$ small enough so that both maps $f=h_1^{-2}\circ h_2^2$ and $\tilde{f}=h_1^{-2}\circ\left( R_{\theta}^{-1}\circ h_2^2\circ R_{\theta}\right)$ are small perturbations of the contraction $f_0(z)=\lambda_0z$ and $\tilde{g}=h_1^{-2}\circ\left( R_{\theta}^{-1}\circ h_2^2\circ R_{\theta}\right)$ of the identity on the unit ball centered at $P$. Then in the same fashion as in \cref{Lemma: Fixed point Henan map} or the related results $\tilde{f}$ is a linearizable contraction fixing some point $P'$ near $P$. Going to the eigenvector coordinates as the entries of $D_{P'}\tilde{g}^{\pm 1} $ vary holomorphically with respect to $\theta$ up to picking a small $\theta$ we have that in the eigenvector coordinates, these matrices have the generic properties required as $B^{\pm 1}$ have those properties and those were open conditions. The proof is done. 

\end{proof}
The figure below illustrates the  constructed Fatou component:
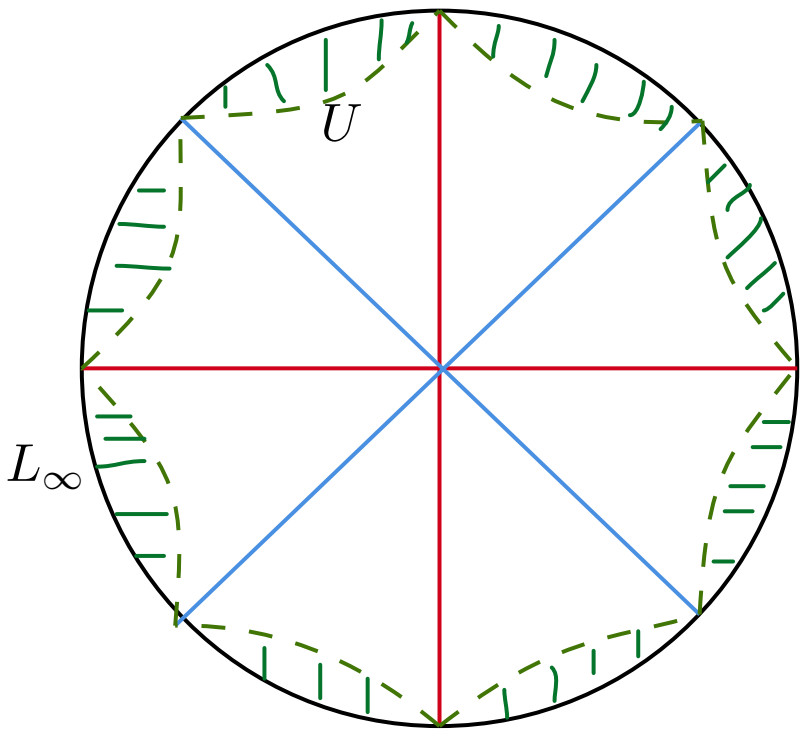
\begin{center}
\tikzset{every picture/.style={line width=0.75pt}} 

    \begin{tikzpicture}[x=0.75pt,y=0.75pt,yscale=-0.7,xscale=0.7]

\draw [color={rgb, 255:red, 208; green, 2; blue, 27 }  ,draw opacity=1 ]   (307.76,23) -- (307.76,279.48) ;
\draw   (179.52,151.24) .. controls (179.52,80.42) and (236.93,23) .. (307.76,23) .. controls (378.58,23) and (436,80.42) .. (436,151.24) .. controls (436,222.07) and (378.58,279.48) .. (307.76,279.48) .. controls (236.93,279.48) and (179.52,222.07) .. (179.52,151.24) -- cycle ;
\draw [color={rgb, 255:red, 208; green, 2; blue, 27 }  ,draw opacity=1 ]   (179.52,151.24) -- (436,151.24) ;
\draw [color={rgb, 255:red, 74; green, 144; blue, 226 }  ,draw opacity=1 ]   (402,62.48) -- (213,243.48) ;
\draw [color={rgb, 255:red, 74; green, 144; blue, 226 }  ,draw opacity=1 ]   (215,61.48) -- (221.11,67.33) -- (401,239.48) ;
\draw [color={rgb, 255:red, 65; green, 117; blue, 5 }  ,draw opacity=1 ] [dash pattern={on 4.5pt off 4.5pt}]  (215,61.48) .. controls (277,58.48) and (274,56.48) .. (307.76,23) ;
\draw [color={rgb, 255:red, 65; green, 117; blue, 5 }  ,draw opacity=1 ] [dash pattern={on 4.5pt off 4.5pt}]  (307.76,23) .. controls (334,49.48) and (354,66.48) .. (402,62.48) ;
\draw [color={rgb, 255:red, 65; green, 117; blue, 5 }  ,draw opacity=1 ] [dash pattern={on 4.5pt off 4.5pt}]  (179.52,151.24) .. controls (222,112.48) and (214,103.48) .. (215,61.48) ;
\draw [color={rgb, 255:red, 65; green, 117; blue, 5 }  ,draw opacity=1 ] [dash pattern={on 4.5pt off 4.5pt}]  (213,243.48) .. controls (217,195.48) and (215,189.48) .. (179.52,151.24) ;
\draw [color={rgb, 255:red, 65; green, 117; blue, 5 }  ,draw opacity=1 ] [dash pattern={on 4.5pt off 4.5pt}]  (307.76,279.48) .. controls (285,260.48) and (254,242.48) .. (213,243.48) ;
\draw [color={rgb, 255:red, 65; green, 117; blue, 5 }  ,draw opacity=1 ] [dash pattern={on 4.5pt off 4.5pt}]  (307.76,279.48) .. controls (324.9,266.01) and (338.54,258.34) .. (350.58,253.44) .. controls (368.9,245.98) and (383.49,244.92) .. (401,239.48) ;
\draw [color={rgb, 255:red, 65; green, 117; blue, 5 }  ,draw opacity=1 ] [dash pattern={on 4.5pt off 4.5pt}]  (402,62.48) .. controls (406,112.48) and (407,117.48) .. (436,151.24) ;
\draw [color={rgb, 255:red, 65; green, 117; blue, 5 }  ,draw opacity=1 ] [dash pattern={on 4.5pt off 4.5pt}]  (401,239.48) .. controls (404,187.48) and (410,183.48) .. (436.48,149.73) ;
\draw  [color={rgb, 255:red, 5; green, 117; blue, 43 }  ,draw opacity=1 ][line width=0.75] [line join = round][line cap = round] (231,50.48) .. controls (231,52.82) and (231,55.15) .. (231,57.48) ;
\draw  [color={rgb, 255:red, 5; green, 117; blue, 43 }  ,draw opacity=1 ][line width=0.75] [line join = round][line cap = round] (246,42.48) .. controls (250.48,46.96) and (247.95,51.44) .. (252,55.48) ;
\draw  [color={rgb, 255:red, 5; green, 117; blue, 43 }  ,draw opacity=1 ][line width=0.75] [line join = round][line cap = round] (267,33.48) .. controls (267,39.48) and (267,45.48) .. (267,51.48) ;
\draw  [color={rgb, 255:red, 5; green, 117; blue, 43 }  ,draw opacity=1 ][line width=0.75] [line join = round][line cap = round] (287,26.48) .. controls (287,32.17) and (286,35.08) .. (286,40.48) ;
\draw  [color={rgb, 255:red, 5; green, 117; blue, 43 }  ,draw opacity=1 ][line width=0.75] [line join = round][line cap = round] (298,27.48) .. controls (296.77,29.95) and (297.23,32.02) .. (296,34.48) ;
\draw  [color={rgb, 255:red, 5; green, 117; blue, 43 }  ,draw opacity=1 ][line width=0.75] [line join = round][line cap = round] (200,87.48) .. controls (203,87.48) and (206,87.48) .. (209,87.48) ;
\draw  [color={rgb, 255:red, 5; green, 117; blue, 43 }  ,draw opacity=1 ][line width=0.75] [line join = round][line cap = round] (193,99.48) .. controls (198.34,99.48) and (203.66,100.48) .. (209,100.48) ;
\draw  [color={rgb, 255:red, 5; green, 117; blue, 43 }  ,draw opacity=1 ][line width=0.75] [line join = round][line cap = round] (192,114.48) .. controls (198.83,114.48) and (204.03,115.48) .. (211,115.48) ;
\draw  [color={rgb, 255:red, 5; green, 117; blue, 43 }  ,draw opacity=1 ][line width=0.75] [line join = round][line cap = round] (182,130.48) .. controls (186,130.48) and (190,130.48) .. (194,130.48) ;
\draw  [color={rgb, 255:red, 5; green, 117; blue, 43 }  ,draw opacity=1 ][line width=0.75] [line join = round][line cap = round] (185,186.48) .. controls (191.91,186.48) and (194.19,184.48) .. (202,184.48) ;
\draw  [color={rgb, 255:red, 5; green, 117; blue, 43 }  ,draw opacity=1 ][line width=0.75] [line join = round][line cap = round] (188,176.48) .. controls (192.67,176.48) and (197.33,176.48) .. (202,176.48) ;
\draw  [color={rgb, 255:red, 5; green, 117; blue, 43 }  ,draw opacity=1 ][line width=0.75] [line join = round][line cap = round] (192,203.48) .. controls (198,203.48) and (204,203.48) .. (210,203.48) ;
\draw  [color={rgb, 255:red, 5; green, 117; blue, 43 }  ,draw opacity=1 ][line width=0.75] [line join = round][line cap = round] (185,168.48) .. controls (189,168.48) and (193,168.48) .. (197,168.48) ;
\draw  [color={rgb, 255:red, 5; green, 117; blue, 43 }  ,draw opacity=1 ][line width=0.75] [line join = round][line cap = round] (199,218.48) .. controls (202.33,218.48) and (205.67,218.48) .. (209,218.48) ;
\draw  [color={rgb, 255:red, 5; green, 117; blue, 43 }  ,draw opacity=1 ][line width=0.75] [line join = round][line cap = round] (209,218.48) .. controls (209,218.48) and (209,218.48) .. (209,218.48) ;
\draw  [color={rgb, 255:red, 5; green, 117; blue, 43 }  ,draw opacity=1 ][line width=0.75] [line join = round][line cap = round] (245,251.48) .. controls (245,255.15) and (245,258.82) .. (245,262.48) ;
\draw  [color={rgb, 255:red, 5; green, 117; blue, 43 }  ,draw opacity=1 ][line width=0.75] [line join = round][line cap = round] (265,257.48) .. controls (265,261.48) and (265,265.48) .. (265,269.48) ;
\draw  [color={rgb, 255:red, 5; green, 117; blue, 43 }  ,draw opacity=1 ][line width=0.75] [line join = round][line cap = round] (282,262.48) .. controls (282,266.48) and (282,270.48) .. (282,274.48) ;
\draw  [color={rgb, 255:red, 5; green, 117; blue, 43 }  ,draw opacity=1 ][line width=0.75] [line join = round][line cap = round] (331,266.48) .. controls (331,269.83) and (332,273.13) .. (332,276.48) ;
\draw  [color={rgb, 255:red, 5; green, 117; blue, 43 }  ,draw opacity=1 ][line width=0.75] [line join = round][line cap = round] (348,258.48) .. controls (350.84,261.32) and (349,266.47) .. (349,270.48) ;
\draw  [color={rgb, 255:red, 5; green, 117; blue, 43 }  ,draw opacity=1 ][line width=0.75] [line join = round][line cap = round] (363,252.48) .. controls (363,255.15) and (363,257.82) .. (363,260.48) ;
\draw  [color={rgb, 255:red, 5; green, 117; blue, 43 }  ,draw opacity=1 ][line width=0.75] [line join = round][line cap = round] (379,245.48) .. controls (379,248.48) and (379,251.48) .. (379,254.48) ;
\draw  [color={rgb, 255:red, 5; green, 117; blue, 43 }  ,draw opacity=1 ][line width=0.75] [line join = round][line cap = round] (406,220.48) .. controls (408.33,220.48) and (410.67,220.48) .. (413,220.48) ;
\draw  [color={rgb, 255:red, 5; green, 117; blue, 43 }  ,draw opacity=1 ][line width=0.75] [line join = round][line cap = round] (410,202.48) .. controls (413.33,202.48) and (416.67,202.48) .. (420,202.48) ;
\draw  [color={rgb, 255:red, 5; green, 117; blue, 43 }  ,draw opacity=1 ][line width=0.75] [line join = round][line cap = round] (412,193.48) .. controls (416,193.48) and (420,193.48) .. (424,193.48) ;
\draw  [color={rgb, 255:red, 5; green, 117; blue, 43 }  ,draw opacity=1 ][line width=0.75] [line join = round][line cap = round] (420,179.48) .. controls (423.33,179.48) and (426.67,179.48) .. (430,179.48) ;
\draw  [color={rgb, 255:red, 5; green, 117; blue, 43 }  ,draw opacity=1 ][line width=0.75] [line join = round][line cap = round] (424,170.48) .. controls (427,170.48) and (430,170.48) .. (433,170.48) ;
\draw  [color={rgb, 255:red, 5; green, 117; blue, 43 }  ,draw opacity=1 ][line width=0.75] [line join = round][line cap = round] (410,78.48) .. controls (408,80.48) and (406,82.48) .. (404,84.48) ;
\draw  [color={rgb, 255:red, 5; green, 117; blue, 43 }  ,draw opacity=1 ][line width=0.75] [line join = round][line cap = round] (419,85.48) .. controls (419,88.28) and (411,89.78) .. (411,94.48) ;
\draw  [color={rgb, 255:red, 5; green, 117; blue, 43 }  ,draw opacity=1 ][line width=0.75] [line join = round][line cap = round] (423,97.48) .. controls (423,101.38) and (413.87,108.61) .. (411,111.48) ;
\draw  [color={rgb, 255:red, 5; green, 117; blue, 43 }  ,draw opacity=1 ][line width=0.75] [line join = round][line cap = round] (428,113.48) .. controls (423.46,118.03) and (422.54,117.94) .. (418,122.48) ;
\draw  [color={rgb, 255:red, 5; green, 117; blue, 43 }  ,draw opacity=1 ][line width=0.75] [line join = round][line cap = round] (431,124.48) .. controls (429.53,125.95) and (425.77,130.48) .. (424,130.48) ;
\draw  [color={rgb, 255:red, 5; green, 117; blue, 43 }  ,draw opacity=1 ][line width=0.75] [line join = round][line cap = round] (329,28.48) .. controls (329,31.57) and (327,34.24) .. (327,39.48) ;
\draw  [color={rgb, 255:red, 5; green, 117; blue, 43 }  ,draw opacity=1 ][line width=0.75] [line join = round][line cap = round] (349,33.48) .. controls (349,39.08) and (347.32,41.22) .. (346,46.48) ;
\draw  [color={rgb, 255:red, 5; green, 117; blue, 43 }  ,draw opacity=1 ][line width=0.75] [line join = round][line cap = round] (364,42.48) .. controls (364,46.88) and (361.21,51.07) .. (359,55.48) ;
\draw  [color={rgb, 255:red, 5; green, 117; blue, 43 }  ,draw opacity=1 ][line width=0.75] [line join = round][line cap = round] (381,48.48) .. controls (381,50.83) and (379.26,60.48) .. (376,60.48) ;
\draw  [color={rgb, 255:red, 5; green, 117; blue, 43 }  ,draw opacity=1 ][line width=0.75] [line join = round][line cap = round] (391,57.48) .. controls (391,60.69) and (389.03,63.45) .. (387,65.48) ;

\draw (263,54.4) node [anchor=north west][inner sep=0.75pt]    {$U$};
\draw (150,176.4) node [anchor=north west][inner sep=0.75pt]    {$L_{\infty }$};

\end{tikzpicture}
\end{center}

\begin{defi}
    Let $\nu$ be a probability measure finitely supported in $\Gamma
'$, we say that a Borel probability measure $\mu$ on $\C^2$ is $\nu$-stationary if 
\begin{equation*}
    \displaystyle\sum_{f\in \supp \nu}\nu(f)f_*\mu=\mu.
\end{equation*}
We say that $\mu$ is $\nu$-ergodic if it is a extremal $\nu$-stationary measure.
\end{defi}
  To prove \textbf{Theorem C} we use the Fact that $\Gamma'\cong \F_2$ and hence by a Theorem of Kesten (as it appears on \cite[Page 22]{quint}) there exist some $\epsilon>0$ such that almost surely for $\omega\in \{h_1^{\pm 1}, \tilde{h}^{\pm1}_2\}^\N$ we have $\mbox{length}(S_n(\omega))\geq \epsilon n$ for large $n$. We also make use of the following Theorem that follows form the classical Ergodic Theorem:
\begin{theo}[{\cite[Random Ergodic Theorem 4.1.1]{furman}}]\label{RET} Let $(X,\mu)$ be a probability space let $\Gamma$ be a group acting continuously on $X$. If $\mu$ is $\nu$-ergodic and $f\in L^1(X,\mu)$ then for $\nu^\N$-a.e. $\omega\in \Gamma^\N$ and $\mu$-a.e. $x$ we have:

\begin{equation}
  \displaystyle \lim_{N \to \infty}\frac{1}{N}\sum_{n=1}^Nf(s_n(\omega)\cdot x)=\int_X fd\mu. 
\end{equation}
    
\end{theo}

\begin{proof}[Proof of Theorem C]
A sketch of the proof for the case of $\nu=\frac{1}{4}\left(\delta_{h_1}+\delta_{h_1^{-1}}+\delta_{\tilde{h}_2}+\delta_{\tilde{h}_2^{-1}}\right)$ reads as follows: observe that is enough to show that the sets $U$, $W_1, W_2, W_3$ and $W_4$ that were constructed in the proof of \textbf{Theorem B} have measure zero as their union is a neighborhood of $\mathcal{L}_{\infty}$. For $U$ this follows as we can use the $\nu$-stationary property to write $\mu$ as invariant on average for reduced words of any length, in particular: 
\begin{equation}\label{eq: neat formula}
   \mu(U)=\frac{1}{\left| \Omega_n\right|}\displaystyle\sum_{\omega\in \Omega_n}\mu(\omega U) 
\end{equation}
where $\Omega_n$ is the set of reduced words of length $n$ (this because of the symmetry of the weights\footnote{It can be proved by induction.}). Given $\epsilon>0$, we can use inner regularity to find some ball of the origin $B_{R}(0)$ such that $\mu(\C^2\setminus \overline{B}_{R}(0))<\epsilon$. Because of \eqref{Eq: increasing U} we have: for all $t>0$ exists some $k_0\in \N$ such that if $(x,y)\in U$ and $w=\omega_k\dots\omega_1\in \Gamma'$ is a reduced word with $k\geq k_0$ then $w(x,y)\notin \overline{B}_R(0)$. Hence,

\begin{equation}\label{Eq: 1/4 weights}
    \mu(U)\leq \frac{1}{\left| \Omega_k\right|}\displaystyle\sum_{\omega\in \Omega_k}\mu(\C^2\setminus \overline{B}_{R}(0))<\frac{1}{\left| \Omega_k\right|}\displaystyle\sum_{\omega\in \Omega_k}\epsilon=\epsilon.
\end{equation}
Thus $\mu(U)=0$ as $\epsilon>0$ was arbitrary. To show the same for the truncated cones is more delicate: Suppose that $\mu(W_1)>0$ and assume without losing generality that $\mu$ is $\nu$-ergodic (as we can go to an ergodic decomposition of $\mu$) given $\epsilon>0$ by inner regularity there exists a compact set $K_\epsilon\subset W_1\subset \C^2$ with $0<\mu(W_1)-\epsilon<\mu(K_\epsilon)$. Then by the Random Ergodic Theorem: for $\nu^\N$-a.e. $\omega$ and $\mu$-a.e. $(x,y)$ we have

   \begin{equation}\label{eq: random}
       \displaystyle \lim_{N \to \infty}\frac{1}{N}\sum_{n=1}^N{\chi}_{K_\epsilon}(s_n(\omega)\cdot (x,y))=\mu(K_\epsilon)
   \end{equation}

 Without losing generality assume $(x,y)\in K_\epsilon$ (as this has non-zero measure) and consider sequences that start with $h_2$. This is possible as $\nu^\N(\{\tilde{h}_2\}\times (\Gamma')^\N)>0$, then \eqref{eq: random} is achieved by almost every such sequence. We highlighted that for generic $\omega$ the length of $S_n(\omega)$ grows linearly by Kesten's Theorem. This guarantees that almost surely eventually  $(x,y)$ will go out of $K_\epsilon$ and will not comeback, a contradiction. So, $\mu(W_1)=0$, an analogous reasoning works for the other cones. For the general proof: Instead of using \eqref{Eq: 1/4 weights} We can use \cref{RET} as we did with the truncated cones to show $\mu(U)=0$ in the general case also. Notice the reasoning for the truncated cones does not rely on the symmetry of the weights, so this works in general. 
   
\end{proof}
\begin{rem}
    Notice that we conjugated by  a rotation in order to separate the 4 indeterminacies of the two H\'enon type maps and their inverses in $\CP^2$ but we could have accomplished this by conjugating with some other type of map like an affine map for example. Then the results followin the same fashion for these examples too. 
\end{rem}
We conclude this section by deriving an immediate corollary of \textbf{Theorem C}.
\begin{coro}
    If the filled Julia sets $K(h_1)$ and $K(\tilde{h}_2)$ are disjoint and $\nu$ is supported in $\{h_1, h_1^{-1}, \tilde{h}_2, \tilde{h}^{-1}_2\}$ then there are not $\nu$-stationary measures.
\end{coro}

\appendix 
\section{Proofs of auxiliary results:}\label{sec: appendix A}
\begin{proof}[Proof of \cref{Theo: folklore} ]
Suppose there exist a point $P\in \C^2$ with a small ball $\B^2_r(P')$ centered on another $P'\in\C^2$ such that $\B^2_r(P')\subset \overline{\{h^n(P)\}_{n\in\Z}}.$ Notice that $\B^2_r(P')\cap \mathcal{F}^+(h)\neq \emptyset$ as $\mbox{Int}(J^+)=\emptyset.$  As the Fatou set is an open set, up to reducing the radius $r>0$ we can assume without losing generality that $\B^2_r(P')\subset \Omega$ where $\Omega$ is a component of the Fatou set $\mathcal{F}^+(h)$. By the hypothesis there is an accumulation point $Q\in \B^2_r(P)$ with $(n_k)_{k=1}^\infty$ with $h^{n_k}(P)\underset{k\to\infty}{\to} Q$. Notice also, that as the Fatou set is totally invariant then we have $\{h^n(P)\}_{n\in\Z}\subset \mathcal{F}^+(h)$. Clearly as $Q\in\Omega$ is an accumulation point of the orbit of $h^{n_{k_0}}(P)\in \Omega$ then $\Omega$ is recurrent. As $\Omega$ is a component this implies that it is periodic, say $h^n(\Omega)=\Omega$ for some $n\geq 1$. 
    Hence, up to going to an iterate of $h$ we have $\Omega$ is a recurring invariant Fatou component. In the work of \cite{BedfordSmilleRecurrence} (see also \cite[Theorem 5]{Peters-Lyubich}) it was shown that there are three  possible cases:
    \begin{enumerate}
        \item $\Omega$ is the basin of attraction of a fixed point in $\Omega$.
        \item For any compact $K\subset  \Omega$ (like for example $K=\overline{\B^2_{r/2}(P')}$) we have that $f^n(K)\to \Sigma$ where $\Sigma$ is a Riemann surface.
        \item $\Omega$ is a Siegel domain. More precisely, $G=\overline{\{h^{kn}|_{\Omega}\}_{k=1}^\infty}\leq \mbox{Aut}(\Omega)$ with $G\cong \T^k\times F$ where $k=1$ or 2 and $F$ is a finite group (see for example \cite[Prop. 1.3]{ClassificationFornaessSibony})

    \end{enumerate}
    But notice that none of these cases is compatible with the orbit of $h^{n_{k_0}}(P)$ being dense in $\B^2_r(P')$. So, we have a contradiction.
    \end{proof}

\bibliographystyle{alpha}
\bibliography{main.bib}
 
\end{document}